\documentclass[11pt,twoside,a4paper]{article}

\usepackage{graphicx,url}
\usepackage{setspace}
\usepackage{enumerate,lineno,setspace,float}
\usepackage[small,compact]{titlesec}
\usepackage{amsmath,amsfonts,amssymb,amsthm}
\usepackage{geometry}
\usepackage{fancyhdr}
\usepackage{amssymb,amsmath}
\usepackage{latexsym}

\newtheorem{Theorem}{Theorem}[section]
\newtheorem{Definition}[Theorem]{Definition}

\newtheorem{Lemma}[Theorem]{Lemma}
\newtheorem{Example}[Theorem]{Example}
\newtheorem{Observation}[Theorem]{Observation}

\newtheorem{Question}[Theorem]{Question}

\usepackage{color}

\definecolor{VeryLightBlue}{rgb}{0.9,0.9,1}
\definecolor{LightBlue}{rgb}{0.8,0.8,1}
\definecolor{MidBlue}{rgb}{0.5,0.5,1}
\definecolor{DarkBlue}{rgb}{0,0,0.6}
\definecolor{Blue}{rgb}{0,0,1}
\definecolor{Gold}{rgb}{1,0.843,0}
\definecolor{LightGreen}{rgb}{0.88,1,0.88}
\definecolor{MidGreen}{rgb}{0.6,1,0.6}
\definecolor{DarkGreen}{rgb}{0,0.6,0}
\definecolor{VeryLightYellow}{rgb}{1,1,0.9}
\definecolor{LightYellow}{rgb}{1,1,0.6}
\definecolor{MidYellow}{rgb}{1,1,0.5}
\definecolor{DarkYellow}{rgb}{1,1,0.2}
\definecolor{DarkPurple}{rgb}{.6,0,1}
\definecolor{Red}{rgb}{1,0,0}
\definecolor{VeryLightRed}{rgb}{1,0.9,0.9}
\definecolor{LightRed}{rgb}{1,0.8,0.8}
\definecolor{MidRed}{rgb}{1,0.55,0.55}

\long\def\delete#1{}

\input amssym.def
\input amssym.tex

\newcommand{\be}{\begin{equation}}
\newcommand{\ee}{\end{equation}}
\newcommand{\bea}{\begin{eqnarray}}
\newcommand{\eea}{\end{eqnarray}}
\newcommand{\bean}{\begin{eqnarray*}}
\newcommand{\eean}{\end{eqnarray*}}

\def\span{{\rm span}}
\def\rn{{\rm rn}}

\def\l{\lambda}

\begin{document}

\title{Optimal radio labelings of trees}
\author{\textbf{Devsi Bantva}\footnote{Corresponding author.} \\ Lukhdhirji Engineering College, Morvi - 363 642, Gujarat (India) \\ E-mail : devsi.bantva@gmail.com \\ \\ \textbf{Payal Vasoya} \\ Gujarat Technological University, Ahmedabad - 383 824, Gujarat (India) \\ E-mail : prvasoya92@gmail.com }

\pagestyle{myheadings}
\markboth{\centerline{Devsi Bantva and Payal Vasoya}}{\centerline{Optimal radio labelings of trees}}
\date{}
\openup 0.8\jot
\maketitle

\begin{abstract}
For a simple finite connected graph $G$, let $d(u,v)$ denote the distance between $u$ and $v$ in $G$. A radio labeling of a graph $G$ of diameter $d$ is a mapping $f$ : $V(G)$ $\rightarrow$ $\{0, 1, 2,...\}$ such that $|f(u)-f(v)|\geq d + 1 - d(u,v)$ for every pair of distinct vertices $u,v$ of $G$. The radio number $\rn(G)$ of $G$ is the smallest number $k$ such that $G$ has radio labeling $f$ with max$\{f(v):v \in V(G)\}$ = $k$. In \cite[Theorem 3]{Daphne1}, Liu gave a lower bound for the radio number of trees and presented a special class of trees, namely spiders, achieving the lower bound. Denote by $lb(T)$ the lower bound for the radio number of trees given in \cite[Theorem 3]{Daphne1}. A tree $T$ is called a lower bound tree for the radio number if $\rn(T)$ = $lb(T)$, and a non-lower bound tree otherwise. In this paper, we give four sufficient conditions for a tree to be a non-lower bound tree and five sufficient conditions for a tree to be a lower bound tree. We give a technique that converts any tree $T$ to a lower bound tree. We introduce a lower bound index for the radio number of trees and determine the lower bound index for the radio number of two specific trees. \\


\end{abstract}

\section{Introduction}\label{Intro:sec}
The challenge in channel assignment is assigning a channel to each radio station so that two objectives are met: one is that the interference constraints are satisfied, and the other is that the use of channels is minimized. In 1980, Hale \cite{Hale} presented a graph model for the problem, in which a set of vertices represents transmitters and interference between transmitters is classified in two categories, namely major and minor; two vertices are adjacent if the corresponding transmitters have major interference and distance two apart if the corresponding transmitters have minor interference. Motivated by this, Griggs and Yeh \cite{Griggs} introduced the following $L(2,1)$-labeling problem: An \emph{$L(2,1)$-labeling} of a graph $G=(V(G),E(G))$ is a function $f : V(G) \rightarrow \{0,1,2,\ldots\}$ such that $|f(u)-f(v)| \geq 2$ if $d(u,v)=1$ and $|f(u)-f(v)|\geq1$ if $d(u,v)=2$, where $d(u,v)$ denotes the distance between $u$ and $v$, that is, the length of a shortest path between $u$ and $v$ in $G$. The \emph{span} of $f$ is $\span(f) = \max\{|f(u)-f(v)| : u, v \in V(G)\}$, and the minimum span over all $L(2,1)$-labelings of $G$ is called the \emph{$\lambda$-number} of $G$, denoted by $\l(G)$. Readers are referred to \cite{Calamoneri} and \cite{Yeh1} for various research directions and recent results on $L(2,1)$-labeling.  

The distance conditions on vertices were later extended to include pairs of vertices at distances larger than two, up to the maximum distance in graph, namely the diameter of the graph. The diameter of a graph $G$ is defined as $d = \max\{d(u,v) : u,v \in V(G)\}$. Chartrand \emph{et al.} \cite{Chartrand1} introduced the concept of radio labeling as follows.

\begin{Definition}
A radio labeling of a graph $G$ of diameter $d$ is a mapping $f: V(G) \rightarrow \{0,1,2,\ldots\}$ such that for every pair of distinct vertices $u, v$ of $G$,
\begin{equation}\label{def:rn}
|f(u)-f(v)| \geq d + 1 - d(u,v).
\end{equation}
The span of $f$ is defined as $\span(f) = \max \{f(v) : v \in V(G)\}$. The radio number of $G$ is defined as
$$
\rn(G) := \min\{\span(f) : f \mbox{ is a radio labeling of }G\}.
$$
A radio labeling $f$ of $G$ is optimal if $\span(f) = \rn(G)$.
\end{Definition}

A radio labeling problem is a min-max type optimization problem. Note that any optimal radio labeling must assign $0$ to some vertex so that the span of a radio labeling is equal to the maximum label used. Since $d(u,v) < d+1$, where $d$ is the diameter of the graph $G$, any radio labeling assigns different labels to distinct vertices, and hence a radio labeling $f$ induces a linear order $u_{0},u_{1},\ldots,u_{n-1}$ ($n$ = $|V(G)|$) of vertices of $G$ such that $0 = f(u_{0}) < f(u_{1}) < ... < f(u_{n-1}) = \span(f)$. 

In recent years, the radio number of trees has remained the focus of many researchers; see \cite{Bantva1,Bantva2,Chartrand2,Tuza,Li,Daphne1,Liu}. For earlier results on radio labeling, see \cite{Chartrand}. In \cite{Daphne1}, Liu provided a lower bound for the radio number of trees and presented a class of trees, namely spiders, achieving the lower bound. Denote by $lb(T)$ the lower bound for the radio number of trees given in \cite[Theorem 3]{Daphne1}. A tree $T$ is called a lower bound tree for the radio number if $\rn(T) = lb(T)$, and a non-lower bound tree otherwise.

In this paper, we give four sufficient conditions for a tree $T$ to be a non-lower bound tree (Theorem \ref{thm:non}) and five sufficient conditions for a tree $T$ to be a lower bound tree (Theorem \ref{thm:yes}). That is, four sufficient conditions to \cite[Theorem 3]{Daphne1} hold, and five sufficient conditions to \cite[Theorem 3]{Daphne1} do not hold for a tree. Using these results, we discuss the radio number of certain trees (Theorem \ref{thm:BnmLevel}). We provide three characterizations for a lower bound tree $T$ (Theorem \ref{thm:ord}). We give a technique that converts any tree to a lower bound tree (see Theorem \ref{lbt:any}). We introduce the lower bound index for the radio number of trees and determine the lower bound index for the radio number of an odd path and a special class of caterpillars (see Theorems \ref{rn:index1} and \ref{rn:index2}).

\section{Preliminaries}\label{Preli:sec}

\begin{figure}[h!]
  \centering
  \includegraphics[width=0.95\textwidth]{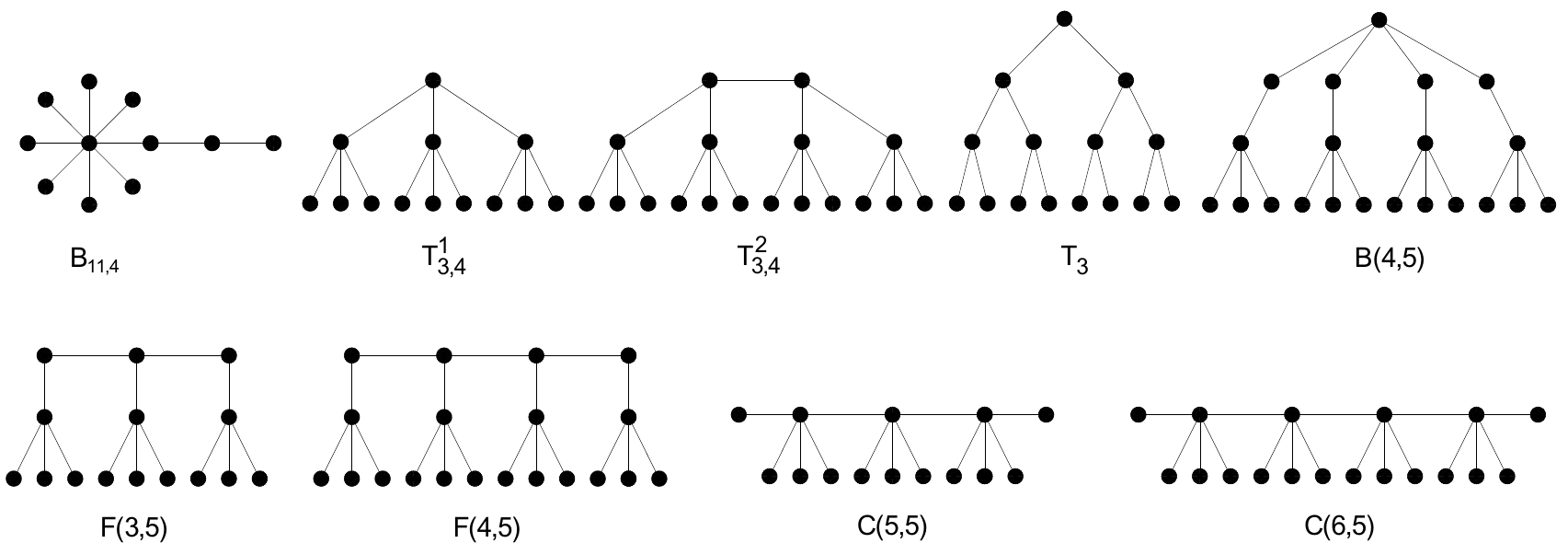}\\
  \caption{Broom tree, level-wise regular trees, complete binary tree, banana tree, firecrackers trees and caterpillars.}\label{TreeListFinal}
\end{figure}

In this section, we define the necessary terms and also present some known results which will be used in the present work. We follow \cite{West} for standard graph-theoretic terms and notations. The \emph{degree} of a vertex $v$ in a graph $G$, denoted by $d(v)$, is the number of incident edges to $v$. The \emph{eccentricity} of a vertex $u$, written $\epsilon(u)$, is $\max_{v \in V(G)}d(u,v)$. The \emph{center} $C(G)$ of a graph $G$ is the subgraph induced by the vertices of minimum eccentricity. A \emph{tree} $T$ is a connected graph that contains no cycle. It is well known that $|C(T)| = 1$ or $2$ for a tree $T$. Moreover, $|C(T)|=1$ if and only if the diameter of $T$ is even, whereas $|C(T)|=2$ if and only if the diameter of $T$ is odd. A $k$-star is a tree consisting of $k$ leaves and another vertex joined to all leaves by edges. A path $P_n$ on $n$ vertices is a tree in which every vertex has degree at most two. A \emph{broom tree} $B_{n,m}$, where $n$ and $m$ are integers such that $n > m \geq 2$, consists of a path $P_m$ together with $n-m$ pendant vertices, all adjacent to the same leaf vertex (vertex of degree $1$) of $P_m$. It is clear that the diameter of $B_{n,m}$ is $m$. A level-wise regular tree is a tree rooted at either a single vertex $w$ or a pair of two adjacent vertices $w$ and $w'$, in which all vertices with the minimum distance $i$ from the root (that is, from $w$, or from the closer of $w$ or $w'$ if two roots are used) have the same degree $m_i$ for $0 \leq i \leq h$, where $h$ denotes the height of the tree, defined as the maximum distance from the root to any leaf vertex. Denote these trees by $T^1 = T^1_{m_0,m_1,\ldots,m_{h-1}}$ with one root, and $T^2 = T^2_{m_0,m_1,\ldots,m_{h-1}}$ with two roots, respectively. A complete $m$-ary tree of height $h$, denoted by $T_{h,m}$, is a single-rooted level-wise regular tree with height $h$, where $m_0 = m$ and $m_i=m+1$ for all $1 \leq i \leq h-1$. A tree $T_{h,2}$ is known as complete binary tree of height $h$, denoted by $T_h$. The $(n,k)$-banana tree $B(n,k)$ is a level-wise regular tree $T^1_{m_0,m_1,m_2}$, where $m_0 = n, m_1 = 2, m_2 = k-1$. The $(n,k)$-firecrackers tree $F(n,k)$ is the tree obtained by taking $n$ copies of a $(k-1)$-star and identifying a leaf of each of them to a vertex of $P_n$. A tree is called a caterpillar if the removal of all its degree-one vertices results in a path, called the spine. Denote by $C(l,m)$ the caterpillar in which the spine has length $l-3$ and all vertices on the spine have degree $m$. See Figure \ref{TreeListFinal} for examples of the above families of trees.

In \cite{Daphne1}, the weight of $T$ from a vertex $v \in V(T)$ is defined as $w_{T}(v)$ = $\sum_{u \in V(T)}d(u,v)$, and the weight of $T$ as $w(T)$ = $\min\{w_{T}(v) : v \in V(T)\}$. A vertex $v \in V(T)$ is a weight center of $T$ if $w_{T}(v)$ = $w(T)$. Denote by $W(T)$ the set of weight centers of $T$. In \cite{Daphne1}, it is proved that the following holds for $W(T)$.

\begin{Lemma}\cite{Daphne1}\label{lem:wt1} If $w$ is a weight center of a tree $T$. Then each component of $T-w$ contains at most $|V(T)|/2$ vertices.
\end{Lemma}

\begin{Lemma}\cite{Daphne1}\label{lem:wt2} Every tree $T$ has one or two weight centers, and $T$ has two weight centers, say $w$ and $w'$, if and only if $ww'$ is an edge of $T$, and $T-ww'$ consists of two equal-sized components.
\end{Lemma}
 
In \cite{Daphne1}, the author viewed a tree $T$ rooted at a vertex $w^*$ and defined the \emph{level function} on $V(T)$ from the fixed root $w^*$ by 
$$L_{w^*}(u) = d(w^*,u) \mbox{ for any }u \in V(T).$$ 
For two vertices $u$ and $v$ of $T$, if $u$ is on the $(w^*,v)$-path ($w^*$ is a weight center), then $u$ is an \emph{ancestor} of $v$, and $v$ is \emph{descendent} of $u$. For $u,v \in V(T)$, define 
$$\phi_{w^*}(u,v) = \max\{L_{w^*}(t) : t \mbox{ is a common ancestor of $u$ and $v$}\}.$$

If $u$ is a neighbour of a weight center $w^*$, then the subtree induced by $u$ together with all its descendants is called a \emph{branch} at $u$. A branch $T_1$ of $T$ is called a \emph{major branch} if there exists a vertex $v \in V(T_1)$ such that $L_{w^*}(v) \geq (d+1)/2$, and a \emph{minor branch} otherwise. Two branches are called \emph{different} if they are induced by two different vertices adjacent to the same weight center $w^*$. 

\begin{Observation}\label{MajorB} Let $T$ be a tree of diameter $d \geq 2$. Then $T$ has at most one major branch, and if $d$ is odd, $T$ has a major branch.   
\end{Observation}

\begin{Lemma}\cite{Daphne1}\label{lem:phi} Let $T$ be a tree rooted at $w^*$. For any $u, v \in V(T)$, the following hold:
\begin{enumerate}[\rm (a)]
\item $\phi_{w^*}(u,v) = 0$ if and only if $u$ and $v$ belong to different branches (unless one of them is $w^*$); 
\item $\phi_{w^*}(u,v) \leq \min\{L_{w^*}(u),L_{w^*}(v)\}$;
\item $d(u,v) = L_{w^*}(u)+L_{w^*}(v)-2\phi_{w^*}(u,v)$.
\end{enumerate}
\end{Lemma}

\section{Radio number of trees}\label{Main:sec}

\subsection{Results}

In \cite{Daphne1}, Liu gave a lower bound for the radio number of trees and provided a necessary and sufficient condition for achieving the lower bound as follows.
\begin{Theorem}\cite[Theorem 3]{Daphne1}\label{thm:liu} Let $T$ be an $n$-vertex tree with diameter $d$. Then
\begin{equation}\label{eq:lb0}
\rn(T) \geq (n-1)(d+1)+1-2w(T).
\end{equation}
Moreover, the equality holds if and only if for every weight center $w^{*}$, there exists a radio labeling $f$ with $0 = f(u_{0}) < f(u_{1}) < \ldots < f(u_{n-1})$, where all the following hold (for all $0 \leq i \leq n-2$);
\begin{enumerate}[\rm (a)]
\item $u_{i}$ and $u_{i+1}$ are in different branches (unless one of them is $w^{*}$);
\item $\{u_{0},u_{n-1}\} = \{w^{*},v\}$, where $v$ is some vertex with $L_{w^{*}}(v) = 1$;
\item $f(u_{i+1}) = f(u_{i})+d+1-L_{w^{*}}(u_{i})-L_{w^{*}}(u_{i+1})$.
\end{enumerate}
\end{Theorem}

Denote by $lb(T)$ the right-hand side of \eqref{eq:lb0}. A tree $T$ is called a \emph{lower bound tree} if $\rn(T)=lb(T)$. A linear order $\vec{V} : u_0,u_1,\ldots,u_{n-1}$ is called an optimal linear order if $f$ defined by Theorem \ref{thm:liu}-(c) is an optimal radio labeling of $T$. It is clear that an optimal linear order $\vec{V}$ of $V(G)$ is not unique. In fact, if $\vec{V} : u_0,u_1,\ldots,u_{n-1}$ is an optimal linear order, then the linear order $\vec{V'} : u_{n-1},u_{n-2},\ldots,u_0$ is also an optimal linear order. The following result gives four sufficient conditions for the lower bound of the radio number of trees given in \eqref{eq:lb0} to be slack.

\begin{Theorem}\label{thm:non} Let $T$ be an $n$-vertex tree of diameter $d \geq 2$ rooted at a weight center $w^*$. Then $T$ is not a lower bound tree if one of the following holds: 
\begin{enumerate}[\rm (a)]
\item there exists a vertex $v \in V(T)$ such that $L_{w^*}(v) > (d+1)/2$;    
\item for every $w \in W(T)$, $d(w)=2$ and $|X| > |W(T)|$, where $X = \{u \in V(T) : L_{w^*}(u) \geq \lfloor(d+1)/2\rfloor\}$;
\item $W(T)=\{w,w'\}$, and one of the weight centers of $T$, say $w$, has two branches only, $T_1$ and $T_2$, such that $T_1$ is a major branch. Let $X = \{u \in V(T_1) : L_{w}(u) \geq (d+1)/2\}$ and $|X| \geq 2$;
\item let $X = \{u \in V(T) : L_{w^*}(u) \geq \lfloor (d+1)/2 \rfloor\}$, and let $T_i,i=1,2,\ldots,k$ be the branches of $T$ such that $|X \cap T_1| \geq |X \cap T_j|$ for $j=2,3,\ldots,k$ and $|X \cap T_1| > 2|\cup_{i=3}^{k}T_i|+1$.
\end{enumerate}
\end{Theorem}

The proof of Theorem \ref{thm:non} is given in Section \ref{Sec32}. Next, we give five sufficient conditions for the lower bound of the radio number of trees given in \eqref{eq:lb0} to be tight.

\begin{Theorem}\label{thm:yes} Let $T$ be an $n$-vertex tree with diameter $d \geq 2$ rooted at a weight center $w^*$. Then $T$ is a lower bound tree if there exists a linear order $u_0,u_1,\ldots,u_{n-1}$ of $V(T)$ such that all the following hold:
\begin{enumerate}[\rm (a)]
\item $L_{w^*}(v) \leq (d+1)/2$ for all $v \in V(T)$;
\item $L_{w^*}(u_0)+L_{w^*}(u_{n-1}) = 1$;
\item one of the following holds:
\begin{enumerate}[\rm (1)]
\item for every segment of vertices $(u_a,\ldots,u_b)$, $u_a,u_{a+1},\ldots,u_{b-1}$ are in different branches while $u_a$ and $u_b$ are in the same branch, where $0 \leq a < b \leq n-1$ and $b \geq a+3$, and $\min\{d(u_t,u_{t+1}) : a \leq t \leq b-1\} \leq (d+3)/2$;
\item $u_i$ and $u_{i+1}$ are in different branches for all $0 \leq i \leq n-2$, and $\min \{d(u_i,u_{i+1})$, $d(u_{i+1},u_{i+2})\} \leq (d+1)/2$ for all $0 \leq i \leq n-3$;
\item $u_i$ and $u_{i+1}$ are in different branches for $0 \leq i \leq n-2$, and $d(u_i,u_{i+1}) \leq (d+1)/2$ for all $0 \leq i \leq n-2$;
\item any two vertices $u_i$ and $u_j$ are in the same branch, then  $j-i \geq d$;  
\item for every $0 \leq i \leq n-3$, $u_i,u_{i+1}$ and $u_{i+2}$ are in different branches, and let $U = (u_{i_1}, u_{i_2}$, $ \ldots,u_{i_k})$ be the ordering of vertices of a branch, where $i_1 < i_2 < \ldots < i_k$, then $\phi_{w^*}(u_{i_p},u_{i_q}) \leq q-p$.
\end{enumerate}
\end{enumerate}
\end{Theorem}

The proof of Theorem \ref{thm:yes} is given right after the proof of Theorem \ref{thm:non} in Section \ref{Sec32}. Using the above results, we proved the following three results. 
\begin{Theorem}\label{thm:BnmLevel}
\begin{enumerate}[\rm (a)]
  \item $B_{n,m}$ is a lower bound tree if and only if $m \leq 3$.
  \item If $m_0 = 2$ and $T^2_{m_0,m_1,\ldots,m_{h-1}} \neq P_{2h}$, then $T^1_{m_0,m_1,\ldots,m_{h-1}}$ and $T^2_{m_0,m_1,\ldots,m_{h-1}}$ are not lower bound trees.
  \item $T_h$ is not a lower bound tree.
\end{enumerate}
\end{Theorem}

In the next result, we give some characteristics of the optimal linear order of $V(T)$ when $T$ is a lower bound tree.
\begin{Theorem}\label{thm:ord} Let $T$ be a lower bound $n$-vertex tree with diameter $d \geq 2$. Then the following hold: 
\begin{enumerate}[\rm (a)]
\item if $W(T) = \{w,w'\}$, then $\{u_0,u_{n-1}\} = \{w,w'\}$ for any optimal linear order $u_0,u_1,\ldots,u_{n-1}$ of $V(T)$; 
\item if $d$ is even, then $|W(T)| = 1$; and if $|W(T)| = 2$, then $d$ is odd;
\item if $W(T) = \{w,w'\}$, then the major branch contains the weight center other than the root. 
\end{enumerate}
\end{Theorem} 

The proofs of Theorems \ref{thm:BnmLevel} and \ref{thm:ord} are presented immediately after that of Theorem \ref{thm:yes} in Section \ref{Sec32}.   

It is interesting and challenging task to find lower bound trees. Note that even the addition or deletion of a vertex or an edge can transform a lower bound tree to a non-lower bound tree, and vice-versa. For example, it is known that a path $P_{2k+1}\;(k \geq 1)$ is not a lower bound tree, but deleting one leaf vertex from a path $P_{2k+1}$ results in a path $P_{2k}$, which is a lower bound tree. Similarly, the converse procedure for a path $P_{2k}$ transforms a lower bound tree to a non-lower bound tree. Some known trees which are either lower bound trees or non-lower bound trees are as follows. In \cite{Liu}, Liu and Zhu determined the radio number of paths. It is easy to check that $P_{2k}$ are lower bound paths, while $P_{2k+1}$ are not lower bound paths. In \cite{Bantva2}, Bantva \emph{et al.} determined the radio number of banana trees $B(n,k)$, firecrackers trees $F(n,k)$ and a special class of caterpillars, namely $C(l,m)$. The $B(n,k)$ and $F(n,k)$ are lower bound trees, while $C(l,m)$ is a lower bound tree when $l$ is even and a non-lower bound tree when $l$ is odd. The radio numbers of level-wise regular trees, where all non-leaf vertices have degree greater than three and complete $m$-ary trees ($m \geq 3$) were determined in \cite{Tuza} and \cite{Li}, respectively, are lower bound trees. However, the complete binary trees, whose radio number is determined in \cite{Li}, are not lower bound trees. Recently, Bantva \emph{et al.} discussed the radio number of two branch trees in \cite{Bantva1}, which is a large class of non-lower bound trees. The following question arises naturally:

\begin{Question}\label{Que1} Is it possible to convert any non-lower bound tree to a lower bound tree of the same diameter by adding new vertices?  
\end{Question}

The answer to the above question is affirmative. We give a technique that converts a tree (regardless of whether it is a lower bound or non-lower bound tree) to a lower bound tree by adding new vertices. 

\begin{figure}[h!]
  \centering
  \includegraphics[width=0.85\textwidth]{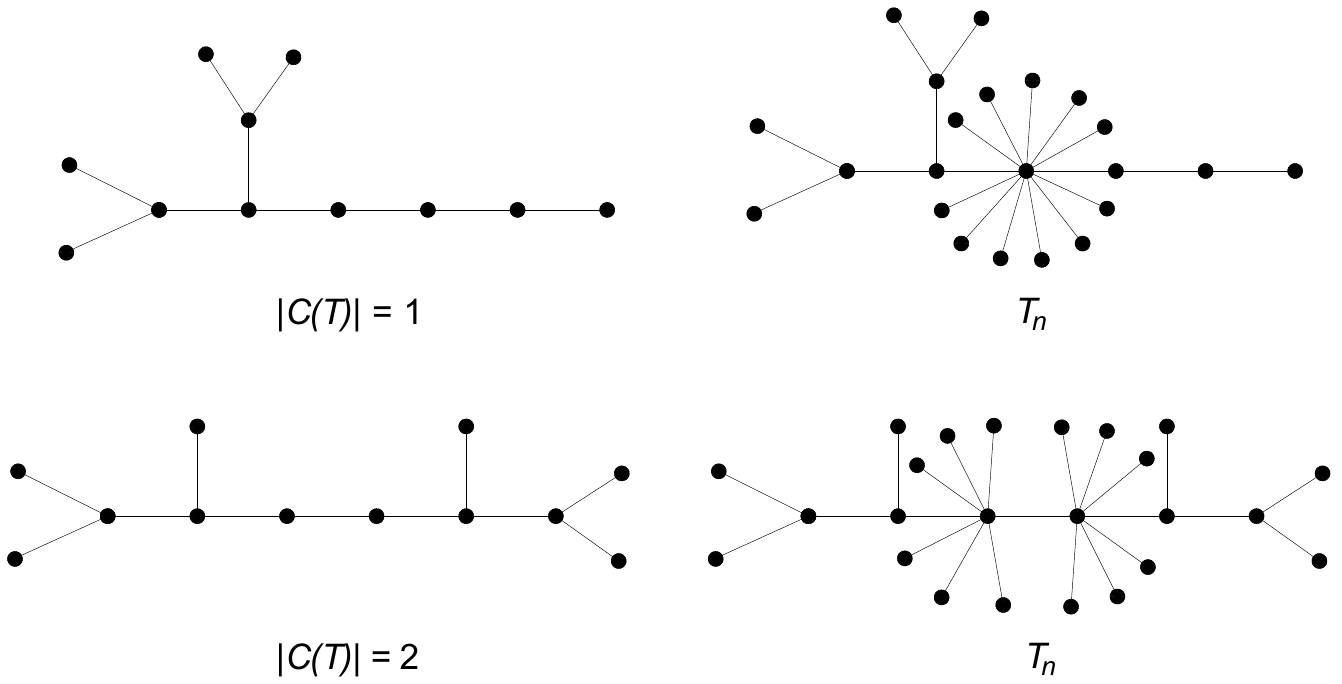}\\
  \caption{Trees with $|C(T)|=1$ and $|C(T)|=2$, and their corresponding trees $T_n$, where $|W(T_n)|=1$ and $|W(T_n)|=2$, respectively.}\label{Tnboth}
\end{figure}

Construct a tree $T_n$ using a given tree $T$ of order $n$ as follows: (1) If $C(T) = \{w\}$, then add $n$ other vertices adjacent to $w$; (2) If $C(T) = \{w,w'\}$, and let $T_1$ and $T_2$ be two components of $T-ww'$ such that $w \in T_1$ and $w' \in T_2$, then add $|T_2|$ other vertices adjacent to $w$ and $|T_1|$ other vertices adjacent to $w'$. Refer to Figure \ref{Tnboth} for examples of the described construction. It is clear that $|T_n| = 2n$ and the diameter of $T_n$ is the same as that of $T$. Moreover, we prove that $W(T_n) = C(T)$ (see Lemma \ref{lem:WTn}). In the next result, we show that $T_n$ is a lower bound tree. 

\begin{Theorem}\label{lbt:any} Let $T$ be an $n$-vertex tree of diameter $d \geq 2$, and let $T_n$ be a tree obtained from $T$ as described above. Then, $T_n$ is a lower bound tree, and
\begin{equation*}
\rn(T_n) = (2n-1)(d+1)-2w(T_n)+1 = lb(T_n).
\end{equation*}
\end{Theorem}

The proof of Theorem \ref{lbt:any} is presented in Section \ref{Sec33}. Note that the above-described techniques convert a non-lower bound tree to a lower bound tree, and a lower bound tree to a larger lower bound tree by adding new vertices. Then again, the following question naturally arises.

\begin{Question} Let $T$ be any tree of order $n$ and diameter $d \geq 2$. What is the minimum number of vertices that must be made adjacent to vertices of $T$ such that the diameter of newly obtained tree $T'$ is the same as that of $T$, and $T'$ is a lower bound tree?
\end{Question}

Define the lower bound index for the radio number of tree $T$ as the minimum number of vertices that must be added to $V(T)$ to make the tree a lower bound tree, denoted by $i_{\rn}(T)$. It is clear that if $T$ is already a lower bound tree, then there is no need to add any vertices, and hence, $i_{\rn}(T) = 0$ for a lower bound tree. Since $P_{2k}, B(n,k), F(n,k), T^1\,(m_i \geq 3), T^2\,(m_i \geq 3)$, and $C(2k,m)$ are lower bound trees, we have 
$$i_{\rn}(P_{2k}) = i_{\rn}(B(n,k)) = i_{\rn}(F(n,k)) = i_{\rn}(T^1) = i_{\rn}(T^2) = i_{\rn}(C(2k,m)) = 0.$$ 
If $T$ is not a lower bound tree, then obviously $i_{\rn}(T) \geq 1$. Since the technique described above converts any tree $T$ on $n$ vertices to a lower bound tree by adding $n$ new vertices, it is clear that $i_{\rn(T)} \leq n$. Hence, as a summary, we have the following result:

\begin{Theorem}\label{rn:index1} Let $T$ be any tree of order $n$ and diameter $d \geq 3$. Then, $0 \leq i_{\rn}(T) \leq n$.
\end{Theorem}

Next, we determine the lower bound index for the radio number of the trees $P_{2k+1}$ and $C(2k+1,m)$.

\begin{Theorem}\label{rn:index2} $i_{\rn}(P_{2k+1}) = i_{\rn}(C(2k+1,m)) = 1$.
\end{Theorem}

The proof of Theorem \ref{rn:index2} is presented right after the proof of Theorem \ref{lbt:any} in Section \ref{Sec33}.

Finally, in the section on further scope of research at the end of the paper, we pose a question regarding the determination of the lower bound index for the radio number of three non-lower bound trees. \bigskip

\subsection{Proofs of Theorems 3.2 to 3.5}\label{Sec32}

In this section, we present the proofs of four results. In the proof of these results, we often compute the following terms for a function $f$ defined by Theorem \ref{thm:liu}-(c) on the linear order $u_0,u_1,\ldots,u_{n-1}$ of $V(T)$ such that $0 = f(u_0) < f(u_1) < \ldots < f(u_{n-1})$. By Theorem \ref{thm:liu}-(c), we have   
\begin{equation*}
\begin{array}{ccl}
f(u_j)-f(u_i) & = & \displaystyle\sum_{t=i}^{j-1}(f(u_{t+1})-f(u_t))  \\
& = & \displaystyle\sum_{t=i}^{j-1}(d+1-L_{w^*}(u_t)-L_{w^*}(u_{t+1})) \\
& = & (j-i)(d+1)-L_{w^*}(u_i)-L_{w^*}(u_j)-2\displaystyle\sum_{t=i+1}^{j-1}L_{w^*}(u_t). \tag{$\star$}
\end{array}
\end{equation*}
If $j = t+1$ and $i = t-1$, then by ($\star$) we have 
\begin{equation*}
f(u_{t+1})-f(u_{t-1}) = 2(d+1)-2L_{w^*}(u_t)-L_{w^*}(u_{t-1})-L_{w^*}(u_{t+1}). \tag{$\star\star$} \bigskip
\end{equation*} 

\begin{Proof} Suppose that (a) holds. Assume that $T$ is a lower bound tree. Then, there exists a radio labeling $f$ with $0 = f(u_0) < f(u_1) < \ldots < f(u_{n-1})$ such that the conditions (a)-(c) hold in Theorem \ref{thm:liu}. Since $v \in V(T)$, there exists some $t$ such that $u_t = v$. By Theorem \ref{thm:liu}-(b), it is clear that $u_t \neq u_0$ and $u_t \neq u_{n-1}$.  Moreover, by Lemma \ref{lem:phi}-(c), $d(u_{t-1},u_{t+1}) = L_{w^*}(u_{t-1})+L_{w^*}(u_{t+1})-2\phi_{w^*}(u_{t-1},u_{t+1})$, where $\phi_{w^*}(u_{t-1},u_{t+1}) \geq 0$. By ($\star\star$), we have 
\begin{equation*}
  \begin{array}{ccl}
    f(u_{t+1})-f(u_{t-1}) & = & 2(d+1)-2L_{w^*}(u_t)-L_{w^*}(u_{t-1})-L_{w^*}(u_{t+1}) \\
     & < & 2(d+1)-2\left(\frac{d+1}{2}\right)-L_{w^*}(u_{t-1})-L_{w^*}(u_{t+1}) \\ 
     & = & d+1-L_{w^*}(u_{t-1})-L_{w^*}(u_{t+1}) \\ 
     & \leq & d+1-(L_{w^*}(u_{t-1})+L_{w^*}(u_{t+1})-2\phi_{w^*}(u_{t-1},u_{t+1})) \\
     & = & d+1-d(u_{t-1},u_{t+1}),  
  \end{array}
\end{equation*}
which is a contradiction with $f$ being a radio labeling of $T$. Hence, our assumption that $T$ is a lower bound tree is not true, which completes the proof of (a).

Suppose that (b) holds. If $T$ has a vertex $v \in V(T)$ such that $L_{w^*}(v) > (d+1)/2$, then $T$ is not a lower bound tree by (a). Hence, assume that $T$ is a tree with $L_{w^*}(v) \leq (d+1)/2$ for all $v \in V(T)$. Assume that $T$ is a lower bound tree. Then, there exists a radio labeling $f$ with $0 = f(u_0) < f(u_1) < \ldots < f(u_{n-1})$ such that the conditions (a)-(c) hold in Theorem \ref{thm:liu}. Since $|X| > |W(T)|$, there exists a vertex $u_t$ in the linear order $u_0,u_1,\ldots,u_{n-1}$ such that $L_{w^*}(u_t) = \lfloor(d+1)/2\rfloor$ and $u_{t-1}, u_{t+1} \neq w^*$. By Theorem \ref{thm:liu}-(a), $d(u_{x-1},u_x) = L_{w^*}(u_{x-1})+L_{w^*}(u_x)$ for $x=t,t+1$. Since $d(w^*)=2$ for every $w^* \in W(T)$, $d(u_{t-1},u_{t+1}) = L_{w^*}(u_{t-1})+L_{w^*}(u_{t+1})-2\phi_{w^*}(u_{t-1},u_{t+1})$, where $\phi_{w^*}(u_{t-1},u_{t+1}) \geq 1$. Now consider $u_{t-1},u_{t+1}$ for \eqref{def:rn}. Using ($\star\star$), we have 
\begin{equation*}
  \begin{array}{ccl}
  f(u_{t+1})-f(u_{t-1}) & = & 2(d+1)-2L_{w^*}(u_t)-L_{w^*}(u_{t-1})-L_{w^*}(u_{t+1}) \\ 
  & = & 2(d+1)-2\left(\lfloor\frac{d+1}{2}\rfloor\right)-L_{w^*}(u_{t-1})-L_{w^*}(u_{t+1}) \\
  & \leq & d+2-L_{w^*}(u_{t-1})-L_{w^*}(u_{t+1}) \\
  & = & d+1-(L_{w^*}(u_{t-1})+L_{w^*}(u_{t+1})-1) \\
  & < & d+1-(L_{w^*}(u_{t-1})+L_{w^*}(u_{t+1})-2\phi_{w^*}(u_{t-1},u_{t+1})) \\ 
  & = & d+1-d(u_{t-1},u_{t+1}),
  \end{array}
\end{equation*}
which is a contradiction with $f$ being a radio labeling of $T$. Hence, our assumption that $T$ is a lower bound tree is not true, which completes the proof of (b).

Suppose that (c) holds. If $T$ has a vertex $v \in V(T)$ such that $L_{w^*}(v) > (d+1)/2$, then $T$ is not a lower bound trees by (a). Hence, assume that $T$ is a tree with $L_{w^*}(v) \leq (d+1)/2$ for all $v \in V(T)$. Assume that $T$ is a lower bound tree. Let $w^* = w$ be fixed as the root of $T$. Then, there exists a radio labeling $f$ with $0 = f(u_0) < f(u_1) < \ldots < f(u_{n-1})$ such that the conditions (a)-(c) hold in Theorem \ref{thm:liu}. Since $\vec{V}' : u_{n-1},u_{n-2},\ldots,u_0$ is an optimal linear order whenever $\vec{V} : u_0,u_1,\ldots,u_{n-1}$ is, without loss of generality, we may assume that $u_0 = w$ and $u_{n-1} = w'$. Let $A = \{u \in V(T) : d(u,w) < d(u,w')\}$ and $B = \{u \in V(T) : d(u,w') < d(u,w)\}$ then by Lemma \ref{lem:wt2}$, |A| = |B|$. Since Theorem \ref{thm:liu} holds for every weight center, we have $X \subset B$; otherwise, if $w^* = w'$ is fixed as the root then there exists a vertex $u \in A$ such that $L_{w^*}(u) > (d+1)/2$, which contradicts our assumption that $L_{w^*}(v) \leq (d+1)/2$ for all $v \in V(T)$. More precisely, note that $A = T_2 \cup \{w^*\}$ and $B = T_1$. By Theorem \ref{thm:liu}-(a), it is clear that for all $0 \leq i \leq n-1$, $u_i$ and $u_{i+1}$ bounce between $A$ and $B$ with $u_0 \in A$ and $u_{n-1} \in B$. It is also clear that $u_{n-1} \notin X$. Since $|X| \geq 2$, there exists a vertex $u_t \in B$ in the linear order $u_0,u_1,\ldots,u_{n-1}$ such that $L_{w^*}(u_t) = (d+1)/2$ and $u_{t-1},u_{t+1} \notin W(T)$. Observe that $d(u_x,u_{x+1}) = L_{w^*}(u_x)+L_{w^*}(u_{x+1})$ for $x=t-1,t$ and $d(u_{t-1},u_{t+1}) = L_{w^*}(u_{t-1})+L_{w^*}(u_{t+1})-2\phi_{w^*}(u_{t-1},u_{t+1})$ with $\phi_{w^*}(u_{t-1},u_{t+1}) \geq 1$. Now consider $u_{t-1},u_{t+1}$ for \eqref{def:rn}. Using ($\star\star$), we obtain
\begin{equation*}
  \begin{array}{ccl}
    f(u_{t+1})-f(u_{t-1}) & = & 2(d+1)-2L_{w^*}(u_t)-L_{w^*}(u_{t-1})-L_{w^*}(u_{t+1}) \\
     & = & 2(d+1)-2\left(\frac{d+1}{2}\right)-L_{w^*}(u_{t-1})-L_{w^*}(u_{t+1}) \\
     & = & d+1-L_{w^*}(u_{t-1})-L_{w^*}(u_{t+1}) \\
     & < & d+1-(L_{w^*}(u_{t-1})+L_{w^*}(u_{t+1})-2\phi_{w^*}(u_{t-1},u_{t+1})) \\
     & = & d+1-d(u_{t-1},u_{t+1}),
  \end{array}
\end{equation*}
which is a contradiction with $f$ being a radio labeling of $T$. Hence, our assumption that $T$ is a lower bound is not true, which completes the proof of (c).

Suppose that (d) holds. We consider the following two cases. 

\textsf{Case-1:} $d$ is even. If $u \in X \cap T_1$ such that $L_{w^*}(u) > d/2$, then $T$ is not a lower bound tree by (a). Hence, assume that $L_{w^*}(u) \leq d/2$ for all $u \in V(T)$. Assume that $T$ is a lower bound tree. Then, there exists a radio labeling $f$ with $0 = f(u_0) < f(u_1) < \ldots < f(u_{n-1})$ such that the conditions (a)-(c) hold in Theorem \ref{thm:liu}. Since $|X \cap T_1| > 2|\cup_{i=3}^kT_i|+1$, there exists a vertex $u_t \in X \cap T_1$ such that $u_{t-1},u_{t+1} \neq w^*$ and $u_{t-1},u_{t+1}$ are in the same branch of $T$. Note that $d(u_{x-1},u_{x}) = L_{w^*}(u_{x-1})+L_{w^*}(u_{x})$ for $x=t,t+1$, and $d(u_{t-1},u_{t+1}) = L_{w^*}(u_{t-1})+L_{w^*}(u_{t+1})-2\phi_{w^*}(u_{t-1},u_{t+1})$ with $\phi_{w^*}(u_{t-1},u_{t+1}) \geq 1$. By ($\star\star$), we have
\begin{equation*}
  \begin{array}{ccl}
   f(u_{t+1})-f(u_{t-1}) & = & 2(d+1)-2L_{w^*}(u_t)-L_{w^*}(u_{t-1})-L_{w^*}(u_{t+1}) \\
    & = & 2(d+1)-2\left(\frac{d}{2}\right)-L_{w^*}(u_{t-1})-L_{w^*}(u_{t+1}) \\
    & = & d+2-L_{w^*}(u_{t-1})-L_{w^*}(u_{t+1}) \\
    & < & d+1-(L_{w^*}(u_{t-1})+L_{w^*}(u_{t+1})-2\phi_{w^*}(u_{t-1},u_{t+1})) \\
    & = & d+1-d(u_{t-1},u_{t+1}),
  \end{array}
\end{equation*}
which is a contradiction with $f$ being a radio labeling of $T$. Hence, our assumption that $T$ is a lower bound tree is not true.

\textsf{Case-2:} $d$ is odd. If $u \in V(T)$ such that $L_{w^*}(u) > (d+1)/2$, then $T$ is not a lower bound tree by (a). Hence, assume that $L_{w^*}(u) \leq (d+1)/2$. Assume that $T$ is a lower bound tree. Then, there exists a radio labeling $f$ with $0 = f(u_0) < f(u_1) < \ldots < f(u_{n-1})$ such that the conditions (a)-(c) hold in Theorem \ref{thm:liu}. Since $|X \cap T_1| > 2|\cup_{i=3}^kT_i|+1$, there exists a vertex $u_t \in X \cap T_1$ such that $u_{t-1},u_{t+1} \neq w^*$ and $u_{t-1},u_{t+1}$ are in the same branch of $T$. Note that $d(u_{x-1},u_x) = L_{w^*}(u_{x-1})+L_{w^*}(u_x)$ for $x = t, t+1$ and $d(u_{t-1},u_{t+1}) = L_{w^*}(u_{t-1})+L_{w^*}(u_{t+1})-2\phi_{w^*}(u_{t-1},u_{t+1})$ with $\phi_{w^*}(u_{t-1},u_{t+1}) \geq 1$. By ($\star\star$), we have 
\begin{equation*}
  \begin{array}{ccl}
   f(u_{t+1})-f(u_{t-1}) & = & 2(d+1)-2L_{w^*}(u_t)-L_{w^*}(u_{t-1})-L_{w^*}(u_{t+1}) \\
    & = & 2(d+1)-2\left(\frac{d+1}{2}\right)-L_{w^*}(u_{t-1})-L_{w^*}(u_{t+1}) \\
    & = & d+1-L_{w^*}(u_{t-1})-L_{w^*}(u_{t+1}) \\
    & < & d+1-(L_{w^*}(u_{t-1})+L_{w^*}(u_{t+1})-2\phi_{w^*}(u_{t-1},u_{t+1})) \\
    & = & d+1-d(u_{t-1},u_{t+1}), 
  \end{array}
\end{equation*}
which is a contradiction with $f$ being a radio labeling of $T$. Hence, our assumption that $T$ is a lower bound tree is not true, which completes the proof. \qed \smallskip
\end{Proof}

\begin{PRoof} Suppose that (a), (b), and (c)-(1) hold. Note that to prove $T$ is lower bound tree, it suffices to prove that a labeling function $f$ defined by Theorem \ref{thm:liu}-(c) for the linear order $u_0,u_1,\ldots,u_{n-1}$ is a radio labeling of $T$. Let $u_i$ and $u_j$ be two arbitrary vertices with $0 \leq i < j \leq n-1$. We prove that $f$ defined by Theorem \ref{thm:liu}-(c) is a radio labeling. If $j-i \geq d$, then $f(u_j)-f(u_i) \geq d \geq d+1-d(u_i,u_j)$ as $f$ is a one-to-one increasing integral function. Hence, assume $j-i < d$. If $u_i$ and $u_j$ are in different branches, then $d(u_i,u_j) = L_{w^*}(u_i)+L_{w^*}(u_j)$. Therefore, by ($\star$) we obtain 
\begin{equation*}
  \begin{array}{ccl}
  f(u_j)-f(u_i) & = & (j-i)(d+1)-L_{w^*}(u_i)-L_{w^*}(u_j)-2\displaystyle\sum_{t=i+1}^{j-1}L_{w^*}(u_t) \\
   & \geq & (j-i)(d+1)-L_{w^*}(u_i)-L_{w^*}(u_j)-2\displaystyle\sum_{t=i+1}^{j-1}\left(\frac{d+1}{2}\right) \\
   & = & (j-i)(d+1)-L_{w^*}(u_i)-L_{w^*}(u_j)-(j-i-1)(d+1) \\
   & = & d+1-L_{w^*}(u_i)-L_{w^*}(u_j) \\
   & = & d+1-d(u_i,u_j)
  \end{array}
\end{equation*}
and hence $f$ is a radio labeling. If $u_i$ and $u_j$ are in the same branch of $T$, then note that $j-i \geq 3$, $\min\{d(u_t,u_{t+1}) : i \leq t \leq j-1\} \leq (d+3)/2$, and $d(u_i,u_j) = L_{w^*}(u_i)+L_{w^*}(u_j)-2\phi_{w^*}(u_i,u_j)$ with $\phi_{w^*}(u_i,u_j) \geq 1$. Since $\min\{d(u_t,u_{t+1}) : i \leq t \leq j-1\} \leq (d+3)/2$, there exists an ordered pair $(u_k,u_{k+1})$, where $i \leq k \leq j-1$, such that $d(u_k,u_{k+1}) \leq (d+3)/2$. Then, $L_{w^*}(u_k)+L_{w^*}(u_{k+1}) \leq (d+3)/2$. First, assume that $k \neq i,j-1$. Hence, using ($\star$), we obtain  
\begin{equation*}
\begin{array}{ccl}
    f(u_j)-f(u_i) & = & (j-i)(d+1)-L_{w^*}(u_i)-L_{w^*}(u_j)-2\displaystyle\sum_{t=i+1}^{j-1}L_{w^*}(u_t) \\
        & \geq & (j-i)(d+1)-L_{w^*}(u_i)-L_{w^*}(u_j)-2(j-i-3)\left(\frac{d+1}{2}\right)-2\left(\frac{d+3}{2}\right) \\
        & = & 2(d+1)-L_{w^*}(u_i)-L_{w^*}(u_j)-2 \\
        & = & d+1-\left(L_{w^*}(u_i)+L_{w^*}(u_j)-2\left(\frac{d-1}{2}\right)\right) \\
        & \geq & d+1-(L_{w^*}(u_i)+L_{w^*}(u_j)-2\phi_{w^*}(u_i,u_j)) \\
        & = & d+1-d(u_i,u_j)
\end{array}
\end{equation*}
and hence $f$ is a radio labeling. If $k = i$, then we consider the following two cases:

\textsf{Case-1:} $d$ is even. In this case, note that $L_{w^*}(u_t) \leq d/2$ for all $t$ as $L_{w^*}(u_t)$ is integer-valued. Moreover, $d(u_i,u_{i+1}) = L_{w^*}(u_i)+L_{w^*}(u_{i+1}) \leq (d+2)/2$, and hence $L_{w^*}(u_{i+1}) \leq (d+2)/2-L_{w^*}(u_i)$. Thus, using ($\star$), we obtain 
\begin{equation*}
\begin{array}{ccl}
    f(u_j)-f(u_i) & = & (j-i)(d+1)-L_{w^*}(u_i)-L_{w^*}(u_j)-2\displaystyle\sum_{t=i+1}^{j-1}L_{w^*}(u_t) \\
        & \geq & (j-i)(d+1)-L_{w^*}(u_i)-L_{w^*}(u_j)-2L_{w^*}(u_{i+1})-2(j-i-2)(\frac{d}{2}) \\
        & \geq & 2d+(j-i)-L_{w^*}(u_i)-L_{w^*}(u_j)-2\left(\frac{d+2}{2}-L_{w^*}(u_i)\right) \\
        & \geq & d+1-(L_{w^*}(u_i)+L_{w^*}(u_j)-2L_{w^*}(u_i)) \\
        & \geq & d+1-(L_{w^*}(u_i)+L_{w^*}(u_j)-2\phi_{w^*}(u_i,u_j)) \\
        & = & d+1-d(u_i,u_j).
\end{array}
\end{equation*}

\textsf{Case-2:} $d$ is odd. In this case, note that $d(u_i,u_{i+1}) = L_{w^*}(u_i)+L_{w^*}(u_{i+1}) \leq (d+3)/2$, and hence $L_{w^*}(u_{i+1}) \leq (d+3)/2-L_{w^*}(u_i)$. Moreover, since $T$ has only one major branch and all other branches are minor, there exists a $l$ with $i < l < j$ such that $L_{w^*}(u_l) \leq (d-1)/2$. Thus, using ($\star$), we obtain
\begin{equation*}
\begin{array}{ccl}
    f(u_j)-f(u_i) & = & (j-i)(d+1)-L_{w^*}(u_i)-L_{w^*}(u_j)-2\displaystyle\sum_{t=i+1}^{j-1}L_{w^*}(u_t) \\
        & \geq & (j-i)(d+1)-L_{w^*}(u_i)-L_{w^*}(u_j)-2L_{w^*}(u_{i+1})-2L_{w^*}(u_l)\\ 
        & & -2(j-i-3)(\frac{d+1}{2}) \\
        & \geq & 3(d+1)-L_{w^*}(u_i)-L_{w^*}(u_j)-2\left(\frac{d+3}{2}-L_{w^*}(u_i)\right)-2\left(\frac{d-1}{2}\right) \\
        & = & d+1-(L_{w^*}(u_i)+L_{w^*}(u_j)-2L_{w^*}(u_i)) \\
        & \geq & d+1-(L_{w^*}(u_i)+L_{w^*}(u_j)-2\phi_{w^*}(u_i,u_j)) \\
        & = & d+1-d(u_i,u_j).
\end{array}
\end{equation*}  

Thus, in both the cases, $f$ is a radio labeling. Similarly, if $k = j-1$, then it is easy to very that $f$ is a radio labeling which completes the proof. 

Suppose that (a), (b), and (c)-(2) hold. Since $u_i$ and $u_{i+1}$ are in different branches for $0 \leq i \leq n-2$, we have $d(u_i,u_{i+1}) = L_{w^*}(u_i)+L_{w^*}(u_{i+1})$. Since $\min\{d(u_i,u_{i+1}),d(u_{i+1},u_{i+2})\} \leq (d+1)/2$ for all $0 \leq i \leq n-3$, we have $\min\{L_{w^*}(u_i)+L_{w^*}(u_{i+1}),L_{w^*}(u_{i+1})+L_{w^*}(u_{i+2})\} \leq (d+1)/2$ and $\max\{L_{w^*}(u_i)+L_{w^*}(u_{i+1}),L_{w^*}(u_{i+1})+L_{w^*}(u_{i+2})\} \leq d$. Note that to prove $T$ is lower bound tree, it suffices to prove that a labeling function $f$ defined by Theorem \ref{thm:liu}-(c) for the linear order $u_0,u_1,\ldots,u_{n-1}$ is a radio labeling of $T$. Let $u_i$ and $u_j$ be two arbitrary vertices with $0 \leq i < j \leq n-1$. We consider the following cases depending on $j-i$. 
\begin{itemize}
  \item If $j-i \geq 4$, then using ($\star$) we have 
  \begin{equation*}
    \begin{array}{ccl}
    f(u_j)-f(u_i) & = & (j-i)(d+1)-\displaystyle\sum_{t=i}^{j-1}(L_{w^*}(u_t)+L_{w^*}(u_{t+1})) \\
     & \geq & (j-i)(d+1)-\left(\frac{j-i}{2}\right)\left(\frac{d+1}{2}\right)-\left(\frac{j-i}{2}\right)d \\
     & = & (j-i)\left(\frac{d+3}{4}\right) \\
     & \geq & d+3 \\
     & > & d+1-d(u_i,u_j).
    \end{array}
  \end{equation*}
  \item If $j=i+3$, then we have the following two possibilities: 
  \begin{enumerate}[\rm (a)]
    \item $\max\{d(u_t,u_{t+1}) : i \leq t \leq j-1\} \leq (d+1)/2$. In this case, observe that $L_{w^*}(u_t)+L_{w^*}(u_{t+1}) \leq (d+1)/2$ for all $i \leq t \leq j-1$. Therefore, by ($\star$), we have 
        \begin{equation*}
          \begin{array}{ccl}
            f(u_j)-f(u_i) & \geq & 3(d+1)-\left(\frac{d+1}{2}+\frac{d+1}{2}+\frac{d+1}{2}\right) \\ 
            & = & 3\left(\frac{d+1}{2}\right) \\ 
            & > & d+1 \\
            & > & d+1-d(u_i,u_j)
          \end{array}
        \end{equation*}
     and hence $f$ is a radio labeling.
    \item $\max\{d(u_t,u_{t+1}) : i \leq t \leq j-1\} > (d+1)/2$. In this case, again we have the following two cases.
  \begin{enumerate}[\rm(1)]
    \item $d(u_i,u_{i+1}) \leq (d+1)/2$, $d(u_{i+1},u_{i+2}) > (d+1)/2$, and $d(u_{i+2},u_{i+3}) \leq (d+1)/2$. In this case, we have $L_{w^*}(u_t)+L_{w^*}(u_{t+1}) \leq (d+1)/2$ for $t=i,i+2$, and $(d+1)/2 < L_{w^*}(u_{i+1})+L_{w^*}(u_{i+2}) \leq d$. Thus, by ($\star$) we have 
        \begin{equation*}
          \begin{array}{ccl}
            f(u_j)-f(u_i) & \geq & 3(d+1)-\left(\frac{d+1}{2}+d+\frac{d+1}{2}\right) \\
            & = & d+2 \\
            & > & d+1-d(u_i,u_j)
          \end{array}
        \end{equation*} and hence $f$ is a radio labeling.
    \item $d(u_i,u_{i+1}) > (d+1)/2$, $d(u_{i+1},u_{i+2}) \leq (d+1)/2$, and $d(u_{i+2},u_{i+3}) > (d+1)/2$. In this case, we have $L_{w^*}(u_t)+L_{w^*}(u_{t+1}) > (d+1)/2$ for $t=i,i+2$, and $L_{w^*}(u_{i+1})+L_{w^*}(u_{i+2}) \leq (d+1)/2$. Thus, by ($\star$) we obtain 
        \begin{equation*}
          \begin{array}{ccl}
            f(u_j)-f(u_i) & = & 3(d+1)-L_{w^*}(u_i)-2(L_{w^*}(u_{i+1})+L_{w^*}(u_{i+2}))-L_{w^*}(u_{i+3}) \\
             & \geq & 3(d+1)-L_{w^*}(u_i)-2\left(\frac{d+1}{2}\right)-L_{w^*}(u_{i+3}) \\
             & = & 2(d+1)-L_{w^*}(u_i)-L_{w^*}(u_{i+3}) \\
             & = & d+1-(L_{w^*}(u_i)+L_{w^*}(u_{i+3})-2\left(\frac{d+1}{2}\right)) \\
             & \geq & d+1-(L_{w^*}(u_i)+L_{w^*}(u_{i+3})-2\phi_{w^*}(u_i,u_{i+3})) \\
             & = & d+1-d(u_i,u_{i+3})
          \end{array}
        \end{equation*}
         and hence $f$ is a radio labeling.
  \end{enumerate}
  \end{enumerate}
  \item If $j=i+2$, then we have the following two cases.
  \begin{enumerate}[\rm (a)]
    \item $d(u_t,u_{t+1}) \leq (d+1)/2$ for $t=i,i+1$. In this case, we have $L_{w^*}(u_t)+L_{w^*}(u_{t+1}) \leq (d+1)/2$ for $t=i,i+1$, and hence, by ($\star$) we get 
        \begin{equation*}
          \begin{array}{ccl}
            f(u_j)-f(u_i) & \geq & 2(d+1)-\left(\frac{d+1}{2}+\frac{d+1}{2}\right) \\
            & = & d+1 \\
            & > & d+1-d(u_i,u_j).
          \end{array}
        \end{equation*}
    \item $d(u_i,u_{i+1}) \leq (d+1)/2$ and $d(u_{i+1},u_{i+2}) > (d+1)/2$. In this case, we have $L_{w^*}(u_i)+L_{w^*}(u_{i+1}) \leq (d+1)/2$, and hence $L_{w^*}(u_{i+1}) \leq (d+1)/2-L_{w^*}(u_i)$. Therefore, by ($\star$) and then using Lemma \ref{lem:phi}, we obtain
         \begin{equation*}
         \begin{array}{ccl}
            f(u_j)-f(u_i) & = & 2(d+1)-(L_{w^*}(u_i)+2L_{w^*}(u_{i+1})+L_{w^*}(u_{i+2})) \\
             & \geq & 2(d+1)-\left(L_{w^*}(u_{i})+2\left(\frac{d+1}{2}\right)-2L_{w^*}(u_i)+L_{w^*}(u_{i+2})\right) \\
             & \geq & d+1-(L_{w^*}(u_i)+L_{w^*}(u_{i+2})-2\phi_{w^*}(u_i,u_j)) \\
             & = & d+1-d(u_i,u_j).
         \end{array}
         \end{equation*}
  \end{enumerate}
  
\end{itemize}
Thus, in all cases, we obtain $f(u_j)-f(u_i) \geq d+1-d(u_i,u_j)$ and hence $f$ is a radio labeling, which completes the proof.  

Suppose that (a), (b), and (c)-(3) hold. Note that to prove $T$ is a lower bound tree, it suffices to prove that the linear order $u_0,u_1,\ldots,u_{n-1}$ of $V(T)$ satisfies condition (c) of Theorem \ref{thm:liu}. Let $u_i$ and $u_j$ be two arbitrary vertices with $0 \leq i < j \leq n-1$. We consider the following cases depending on $j-i$.
\begin{itemize}
  \item If $j \geq i+3$, then by ($\star$) and using $d(u_{i+1},u_{i+2}) = L_{w^*}(u_{i+1})+L_{w^*}(u_{i+2}) \leq \frac{d+1}{2}$ and $d+1-2L_{w^*}(u_{t}) \geq 0$ for all $t=i+3,i+4,\ldots,j-1$, we obtain 
        \begin{equation*}
          \begin{array}{ccl}
          f(u_j)-f(u_i) & = & (j-i)(d+1)-L_{w^*}(u_i)-L_{w^*}(u_j)-2\displaystyle\sum_{t=i+1}^{j-1}L_{w^*}(u_{t}) \\
          & = & 3(d+1)-L_{w^*}(u_i)-L_{w^*}(u_j)-2(L_{w*}(u_{i+1})+L_{w^*}(u_{i+2}))\\ 
          & & +\displaystyle\sum_{t=i+3}^{j-1}(d+1-2L_{w^*}(u_t)) \\
          & \geq & 3(d+1)-L_{w^*}(u_i)-L_{w^*}(u_j)-2(L_{w*}(u_{i+1})+L_{w^*}(u_{i+2})) \\
          & \geq & 3(d+1)-L_{w^*}(u_i)-L_{w^*}(u_j)-2\left(\frac{d+1}{2}\right) \\ 
          & = & 2d+2-L_{w^*}(u_i)-L_{w^*}(u_j) \\
          & = & d+1-\left(L_{w^*}(u_i)+L_{w^*}(u_j)-2\left(\frac{d+1}{2}\right)\right) \\
          & \geq & d+1-(L_{w^*}(u_i)+L_{w^*}(u_j)-2\phi_{w^*}(u_i,u_j)) \\
          & = & d+1-d(u_i,u_j).
          \end{array}
        \end{equation*}

  \item Assume $j=i+2$. We consider the following cases based on position of $u_i$ and $u_j$.
  \begin{enumerate}[\rm (a)]
    \item If $u_i$ and $u_j$ are in different branches of $T$, then $d(u_i,u_j) = L_{w^*}(u_i)+L_{w^*}(u_j)$. Hence, using ($\star$) we have 
        \begin{equation*}
          \begin{array}{ccl}
            f(u_j)-f(u_i) & = & 2(d+1)-L_{w^*}(u_i)-2L_{w^*}(u_{i+1})-L_{w^*}(u_{i+2}) \\
             & \geq & 2(d+1)-L_{w^*}(u_i)-L_{w^*}(u_{i+2})-2\left(\frac{d+1}{2}\right) \\ 
             & = & d+1-L_{w^*}(u_i)-L_{w^*}(u_{i+2}) \\
             & = & d+1-d(u_i,u_j).
          \end{array}
        \end{equation*}
        
    \item If $u_i$ and $u_j$ are in the same branch of $T$, then note that $L_{w^*}(u_{i+1}) \leq (d+1)/2-L_{w^*}(u_i)$. Hence, using ($\star$) we obtain
         \begin{equation*}
           \begin{array}{ccl}
             f(u_j)-f(u_i) & = & 2(d+1)-L_{w^*}(u_i)-2L_{w^*}(u_{i+1})-L_{w^*}(u_{i+2}) \\
              & \geq & 2(d+1)-L_{w^*}(u_i)-2\left(\frac{d+1}{2}-L_{w^*}(u_i)\right)-L_{w^*}(u_{i+2}) \\
              & = & d+1-(L_{w^*}(u_i)+L_{w^*}(u_{i+2})-2L_{w^*}(u_i)) \\
              & \geq & d+1-(L_{w^*}(u_i)+L_{w^*}(u_{i+2})-2\phi_{w^*}(u_i,u_{i+2})) \\
              & = & d+1-d(u_i,u_{i+2}).
           \end{array}
         \end{equation*}
    \end{enumerate}
  \item If $j=i+1$, then $d(u_i,u_j) = L_{w^*}(u_i)+L_{w^*}(u_j)$, and hence $f(u_j)-f(u_i) = d+1-L_{w^*}(u_i)-L_{w^*}(u_j) = d+1-d(u_i,u_j)$. 
\end{itemize}
Thus, in all cases, $f$ is a radio labeling of $T$, and hence $T$ is a lower bound tree. 

Suppose that (a), (b), and (c)-(4) hold. Then to prove that $T$ is a lower bound tree, we show that the linear order $u_0,u_1,\ldots,u_{n-1}$ of $V(T)$ satisfies conditions (a)-(c) of Theorem \ref{thm:liu}. It is clear that the condition (b) is satisfied in Theorem \ref{thm:liu} since $L_{w^*}(u_0)+L_{w^*}(u_{n-1})=1$. Since $d \geq 2$ and $(i+1)-i = 1 < d$, $u_i$ and $u_{i+1}$ are in different branches for $0 \leq i \leq n-2$ by the characteristic of the linear order $u_0,u_1,\ldots,u_{n-1}$ of $V(T)$. Hence, the condition (a) in Theorem \ref{thm:liu} is satisfied. We now prove that the function $f$ defined by the condition (c) of Theorem \ref{thm:liu} on the linear order $u_0,u_1,\ldots,u_{n-1}$ is a radio labeling. Let $u_i$ and $u_j$ be two arbitrary vertices with $0 \leq i < j \leq n-1$. If $u_i$ and $u_j$ are in different branches, then by ($\star$) we have 
\begin{equation*}
  \begin{array}{ccl}
    f(u_j)-f(u_i) & = & (j-i)(d+1)-2\displaystyle\sum_{t=i+1}^{j-1}L_{w^*}(u_t)-L_{w^*}(u_i)-L_{w^*}(u_j) \\
    & \geq & (j-i)(d+1)-2(j-i-1)\left(\frac{d+1}{2}\right)-L_{w^*}(u_i)-L_{w^*}(u_j) \\
    & = & d+1- L_{w^*}(u_i)-L_{w^*}(u_j) \\
    & = & d+1-d(u_i,u_j).
  \end{array}
\end{equation*}
Hence, $f$ is a radio labeling. If $u_i$ and $u_j$ are in the same branch of $T$, then $d(u_i,u_j) = L_{w^*}(u_i)+L_{w^*}(u_j)-2\phi_{w^*}(u_i,u_j)$. We consider the following two possibilities: 

\textsf{Case-1:} $d$ is even. In this case, note that $L_{w^*}(u_i) \leq d/2$ for all $0 \leq i \leq n-1$ and $\phi_{w^*}(u_i,u_j) \leq d/2-1$. Hence, by ($\star$) we have 
\begin{equation*}
  \begin{array}{ccl}
  f(u_j)-f(u_i) & = & (j-i)(d+1)-2\displaystyle\sum_{t=i+1}^{j-1}L_{w^*}(u_t)-L_{w^*}(u_i)-L_{w^*}(u_j) \\
   & \geq & (j-i)(d+1)-2(j-i-1)\left(\frac{d}{2}\right)-L_{w^*}(u_i)-L_{w^*}(u_j) \\ 
   & = & d+(j-i)-L_{w^*}(u_i)-L_{w^*}(u_j) \\
   & = & d+1-(L_{w^*}(u_i)+L_{w^*}(u_j)-(j-i-1)) \\
   & \geq & d+1-(L_{w^*}(u_i)+L_{w^*}(u_j)-(d-1)) \\
   & = & d+1-\left(L_{w^*}(u_i)+L_{w^*}(u_j)-2\left(\frac{d-1}{2}\right)\right) \\
   & > & d+1-\left(L_{w^*}(u_i)+L_{w^*}(u_j)-2\left(\frac{d}{2}-1\right)\right) \\
   & \geq & d+1-(L_{w^*}(u_i)+L_{w^*}(u_j)-2\phi_{w^*}(u_i,u_j)) \\
   & = & d+1-d(u_i,u_j).  
  \end{array}
\end{equation*}
 Hence, $f$ is a radio labeling. 

\textsf{Case-2:} $d$ is odd. In this case, note that $L_{w^*}(u_i) \leq (d+1)/2$ for all $0 \leq i \leq n-1$ and $\phi_{w^*}(u_i,u_j) \leq (d-1)/2$. Moreover, note that $T$ has only one major branch, say $T_1$, in which $L_{w^*}(v) \leq (d+1)/2$, and for all vertices in other branches of $T$, $L_{w^*}(v) \leq (d-1)/2$. Hence, by ($\star$) we have 
\begin{equation*}
  \begin{array}{ccl}
    f(u_j)-f(u_i) & = & (j-i)(d+1)-2\displaystyle\sum_{t=i+1}^{j-1}L_{w^*}(u_t)-L_{w^*}(u_i)-L_{w^*}(u_j) \\
     & \geq & (j-i)(d+1)-2(j-i-2)\left(\frac{d-1}{2}\right)-2\left(\frac{d+1}{2}\right)-L_{w^*}(u_i)-L_{w^*}(u_j) \\
     & = & d+1+2(j-i-2)-L_{w^*}(u_i)-L_{w^*}(u_j) \\
     & = & d+1-(L_{w^*}(u_i)+L_{w^*}(u_j)-2(j-i-2)) \\
     & \geq & d+1-(L_{w^*}(u_i)+L_{w^*}(u_j)-2(d-2)) \\
     & \geq & d+1-\left(L_{w^*}(u_i)+L_{w^*}(u_j)-2\left(\frac{d-1}{2}\right)\right) \\
     & \geq & d+1-(L_{w^*}(u_i)+L_{w^*}(u_j)-2\phi_{w^*}(u_i,u_j)) \\
     & = & d+1-d(u_i,u_j).  
  \end{array}
\end{equation*}
Hence, $f$ is a radio labeling, which completes the proof.

Suppose that (a), (b), and (c)-(5) hold. Note that to prove $T$ is a lower bound tree, it suffices to prove that the linear order $u_0,u_1,\ldots,u_{n-1}$ of $V(T)$ satisfies condition (c) of Theorem \ref{thm:liu}. Let $u_i$ and $u_j$ be two arbitrary vertices of $T$ with $0 \leq i < j \leq n-1$. If $u_i$ and $u_j$ are in different branches of $T$, then $d(u_i,u_j) = L_{w^*}(u_i)+L_{w^*}(u_j)$. By ($\star$), we have 
\begin{equation*}
  \begin{array}{ccl}
  f(u_j)-f(u_i) & = & (j-i)(d+1)-L_{w^*}(u_i)-L_{w^*}(u_j)-2\displaystyle\sum_{t=i+1}^{j-1}L_{w^*}(u_t) \\
   & \geq & (j-i)(d+1)-L_{w^*}(u_i)-L_{w^*}(u_j)-2(j-i-1)\left(\frac{d+1}{2}\right) \\
   & = & d+1-L_{w^*}(u_i)-L_{w^*}(u_j) \\
   & = & d+1-d(u_i,u_j).
  \end{array}
\end{equation*}
Hence, $f$ is a radio labeling. If $u_i$ and $u_j$ are in the same branch of $T$, then $u_i,u_j \in U = (u_{i_1},u_{i_2},\ldots,u_{i_k})$, where $U = (u_{i_1},u_{i_2},\ldots,u_{i_k})$ is the ordering of vertices of a branch of $T$ such that $i_1 < i_2 < \cdots < i_k$. Hence, we have $u_i = u_{i_p}$ and $u_j = u_{i_q}$ for some $p$ and $q$. Note that $j-i \geq 3(q-p)$. We consider the following two cases.

\textsf{Case-1:} $d$ is even. In this case, note that $L_{w^*}(v) \leq d/2$ for all $v \in V(T)$ as $L_{w^*}(v) \leq (d+1)/2$ and $L_{w^*}(v)$ is an integer. Therefore, by ($\star$) we have
\begin{equation*}
  \begin{array}{ccl}
   f(u_j)-f(u_i) & = & (j-i)(d+1)-L_{w^*}(u_i)-L_{w^*}(u_j)-2\displaystyle\sum_{t=i+1}^{j-1}L_{w^*}(u_t) \\
    & \geq & (j-i)(d+1)-L_{w^*}(u_i)-L_{w^*}(u_j)-2(j-i-1)\left(\frac{d}{2}\right) \\
    & = & d+1+(j-i-1)-L_{w^*}(u_i)-L_{w^*}(u_j) \\
    & \geq & d+1+(3(q-p)-1)-L_{w^*}(u_i)-L_{w^*}(u_j) \\
    & \geq & d+1+2(q-p)-L_{w^*}(u_i)-L_{w^*}(u_j) \\
    & \geq & d+1-(L_{w^*}(u_i)+L_{w^*}(u_j)-2\phi_{w^*}(u_i,u_j)) \\
    & = & d+1-d(u_i,u_j). 
  \end{array}
\end{equation*}
Hence, $f$ is a radio labeling.

\textsf{Case-2:} $d$ is odd. In this case, $T$ has one major branch and all other branches are minor branches. If $u_i$ and $u_j$ are in the major branch of $T$, then for $i < t < j$, note that $L_{w^*}(u_t) \leq (d-1)/2$ if $u_t$ is in minor branch, and $L_{w^*}(u_t) \leq (d+1)/2$ if $u_t$ is in the major branch. Since $u_i = u_{i_p}$ and $u_j = u_{i_q}$ are in the major branch, observe that exactly $q-p-1$ vertices from the set $\{u_{i+1},u_{i+2},\ldots,u_{j-1}\}$ are in the major branch. By ($\star$) we have
\begin{equation*}
  \begin{array}{ccl}
    f(u_j)-f(u_i) & = & (j-i)(d+1)-L_{w^*}(u_i)-L_{w^*}(u_j)-2\displaystyle\sum_{t=i+1}^{j-1}L_{w^*}(u_t) \\
     & \geq & (j-i)(d+1)-L_{w^*}(u_i)-L_{w^*}(u_j)-2(j-i-1-(q-p-1))\left(\frac{d-1}{2}\right) \\
     & & -2(q-p-1)\left(\frac{d+1}{2}\right) \\
     & = & d+1+2(j-i-1)-L_{w^*}(u_i)-L_{w^*}(u_j)-2(q-p-1) \\
     & \geq & d+1+2(3(q-p)-1)-L_{w^*}(u_i)-L_{w^*}(u_j)-2(q-p-1) \\
     & = & d+1+4(q-p)-L_{w^*}(u_i)-L_{w^*}(u_j) \\
     & \geq & d+1-(L_{w^*}(u_i)+L_{w^*}(u_j)-2\phi_{w^*}(u_i,u_j)) \\
     & = & d+1-d(u_i,u_j).  
  \end{array}
\end{equation*}
Hence, $f$ is a radio labeling. If $u_i$ and $u_j$ are in minor branch of $T$, then by ($\star$) we have
\begin{equation*}
  \begin{array}{ccl}
    f(u_j)-f(u_i) & = & (j-i)(d+1)-L_{w^*}(u_i)-L_{w^*}(u_j)-2\displaystyle\sum_{t=i+1}^{j-1}L_{w^*}(u_t) \\
     & \geq & (j-i)(d+1)-L_{w^*}(u_i)-L_{w^*}(u_j)-2\left[\left(\frac{2(j-i)}{3}-1\right)\left(\frac{d-1}{2}\right) +\left(\frac{j-i}{3}\right) \left(\frac{d+1}{2}\right)\right] \\
     & = & d+1+2\left(\frac{2(j-i)}{3}-1\right)-L_{w^*}(u_i)-L_{w^*}(u_j) \\
     & \geq & d+1+2\left(\frac{6(q-p)}{3}-1\right)-L_{w^*}(u_i)-L_{w^*}(u_j) \\
     & = & d+1+2(2(q-p)-1)-L_{w^*}(u_i)-L_{w^*}(u_j) \\
     & \geq & d+1+2(q-p)-L_{w^*}(u_i)-L_{w^*}(u_j) \\
     & = & d+1-(L_{w^*}(u_i)+L_{w^*}(u_j)-2(q-p)) \\
     & \geq & d+1-(L_{w^*}(u_i)+L_{w^*}(u_j)-2\phi_{w^*}(u_i,u_j)) \\
     & = & d+1-d(u_i,u_j).  
  \end{array}
\end{equation*}
Hence, $f$ is a radio labeling, which completes the proof. \bigskip \qed
\end{PRoof}

\begin{PRooF} (a) Let $V(B_{n,m}) = \{v_1,v_2,\ldots,v_n\}$ with $E(B_{n,m}) = \{v_iv_{i+1}, v_1v_j : 1 \leq i \leq m-1, m+1 \leq j \leq n\}$. Assume $m \leq 3$. Define a linear order $u_0,u_1,\ldots,u_{n-1}$ as follows: If $m=2$, then for $0 \leq t \leq n-1$, set $u_t := v_{t+1}$. If $m = 3$, then $u_0 = v_1, u_1 = v_3, u_2 = v_4, u_3 = v_{2}$ and for $4 \leq t \leq n-1$, set $u_t := v_{t+1}$. Define $f$ by $f(u_0)=0$ and $f(u_{i+1}) = f(u_i)+d+1-L_{w^*}(u_i)-L_{w^*}(u_{i+1})$ for $0 \leq i \leq n-2$. It is easy to verify that $f$ is a radio labeling of $B_{n,m}$. Note that this linear order satisfies conditions (a)-(c) of Theorem \ref{thm:liu}. Hence, $B_{n,m}$ is lower bound tree. 

Assume $m > 3$. Then, note that there exists a vertex $v \in V(B_{n,m})$ with $L_{w^*}(v) > (m+1)/2$, and hence, by Theorem \ref{thm:non}-(a), $B_{n,m}$ is not a lower bound tree, which completes the proof. 

(b)-(c) Note that $d(w) = 2$ for each $w \in W(T)$ as $m_0 = m = 2$ and $|X| > |W(T)|$ for each of the tree $T$ of the form $T^1_{2,m_1,\ldots,m_{h-1}}$ and $T^2_{2,m_1,\ldots,m_{h-1}}$, and $T_h$, where $X = \{u \in V(T) : L_{w^*}(u) \geq \lfloor \frac{d+1}{2} \rfloor\}$ and $T^2_{2,m_1,\ldots,m_{h-1}} \neq P_{2h}$. Hence, by Theorem \ref{thm:non}-(b), $T^1_{2,m_1,\ldots,m_{h-1}}$, $T^2_{2,m_1,\ldots,m_{h-1}}$, where $T^2_{2,m_1,\ldots,m_{h-1}} \neq P_{2h}$, and $T_h$ are not lower bound trees. \qed \bigskip 
\end{PRooF}

\begin{PROof}~(a) Since $T$ is a lower bound tree, there exists a radio labeling $f$ with $0 = f(u_0) < f(u_1) < \ldots < f(u_{n-1})$ satisfying the conditions (a)-(c) in Theorem \ref{thm:liu}. Without loss of generality, we may assume that $w^* = w$ is fixed as a root. Let $A = \{v \in V(T) : d(v,w) < d(v,w')\}$ and $B = \{v \in V(T) : d(v,w') < d(v,w)\}$. Then, by Lemma \ref{lem:wt2}, $|A| = |B|$. Also, note that $w \in A$, $w' \in B$, and $w$ is the only vertex of $A$ adjacent to $w'$. Without loss of generality, assume that $u_0 = w$. Then, by Theorem \ref{thm:liu} (a)-(b), note that for $0 \leq i \leq n-2$, $u_i$ and $u_{i+1}$ bounce between $A$ and $B$ with $u_0 = w \in A, u_{n-1} \in B$, and $L(u_{n-1})=1$. That is, $u_{n-1}$ is adjacent to $u_0 = w$. Hence, $u_{n-1} = w'$.

(b) Let $T$ be a tree whose diameter $d$ is even. Suppose that $|W(T)|=2$. Let $W(T) = \{w,w'\}$. We fix $w^* = w$ as the root. Let $A = \{x \in V(T) : d(x,w) < d(x,w')\}$ and $B = \{x \in V(T) : d(x,w') < d(x,w)\}$. Then, by Lemma \ref{lem:wt2}, it is clear that $|A| = |B|$. Since $T$ is a lower bound tree, by Theorem \ref{thm:non}-(a), $L_{w^{*}}(v) \leq (d+1)/2$. Since $d$ is even and $L_{w^{*}}(v)$ is an integer, we obtain $L_{w^{*}}(v) \leq d/2$ for all $v \in V(T)$. By Lemma \ref{lem:wt2}, note that there exist two vertices $u \in A$ and $v \in B$ such that $L_{w^*}(u) = L_{w^*}(v) = d/2$. Since Theorem \ref{thm:liu} holds for every weight center, consider when $w'$ is the fixed weight center; call it $w^{**}$. We now fix $w^{**} = w'$ as the root. Then, note that we have $L_{w^{**}}(u) = d/2+1 > (d+1)/2$, which is a contradiction with $T$ being a lower bound tree. Hence, our assumption that $|W(T)|=2$ is not true. Therefore, we conclude that $|W(T)|=1$. 

The proof of the second part is straightforward by taking the contrapositive of the first part and observing that $|W(T)| = 1$ or $2$, and $d$ is either even or odd, which completes the proof. 

(c) Let $T$ be rooted at $w^*=w$. By (b), $d$ is odd and hence by Observation \ref{MajorB}, $T$ has a major branch, say $T_1$. Suppose $w' \not\in T_1$. Let $A = \{v \in V(T) : d(v,w) < d(v,w')\}$ and $B = \{v \in V(T) : d(v,w') < d(v,w)\}$. Then, by Lemma \ref{lem:wt2}, $|A| = |B|$, and $w \in A$ and $w' \in B$. Moreover, observe that $B$ is a branch of $T$ as $w'$ is adjacent to $w$, and $\phi_{w^*}(x,y) \geq 1$ for any $x,y \in B$. Since $w' \not\in T_1$ and $w' \in B$, where $B$ is a branch, it follows that $T_1 \subseteq A$. Since $T$ is a lower bound tree, by Theorem \ref{thm:liu}, there exists a radio labeling $f$ with $0 = f(u_0) < f(u_1) < \ldots < f(u_{n-1})$ such that (a)-(c) in Theorem \ref{thm:liu} hold. Let $u_t$ be a vertex of $T_1$ such that $L_{w^*}(u_t) = (d+1)/2$. Since $u_t \in T_1 \subseteq A$, we have $u_t \in A$, and thus $u_t \not\in B$. By Theorem \ref{thm:liu}-(b), $t \neq 0, n-1$. Moreover, observe that $u_i$ and $u_{i+1}$ bounce between $A$ and $B$ for all $0 \leq i \leq n-2$. Without loss of generality assume that $u_0 \in A$ and $u_{n-1} \in B$ and hence by Theorem \ref{thm:liu}-(a), $t \neq 1$. Since $u_t \not\in B$, $u_{t-1}, u_{t+1} \in B$, and $\phi_{w^*}(u_{t-1},u_{t+1}) \geq 1$. Hence, by ($\star\star$) we have 
\begin{equation*}
  \begin{array}{ccl}
  f(u_{t+1})-f(u_{t-1}) & = & 2(d+1)-L_{w^*}(u_{t+1})-2L_{w^*}(u_{t})-L_{w^*}(u_{t-1}) \\
   & = & 2(d+1)-L_{w^*}(u_{t+1})-2\left(\frac{d+1}{2}\right)-L_{w^*}(u_{t-1}) \\
   & = & d+1-(L_{w^*}(u_{t+1})+L_{w^*}(u_{t-1})) \\
   & < & d+1-(L_{w^*}(u_{t+1})+L_{w^*}(u_{t-1})-2\phi_{w^*}(u_{t+1},u_{t-1})) \\
   & = & d+1-d(u_{t+1},u_{t-1}),  
  \end{array}
\end{equation*}
which is a contradiction with the fact that $f$ is a radio labeling. Therefore, the major branch of $T$ contains the weight center other than the root. \qed \bigskip
\end{PROof}

\subsection{Proofs of Theorems 3.7 and 3.10}\label{Sec33}
In this section, we first prove the following important lemma about $W(T_n)$, which is useful for proving Theorem \ref{lbt:any}.  

\begin{Lemma}\label{lem:WTn} Let $T$ be a tree and $T_n$ the tree obtained from $T$ as described in the paragraph immediately preceding Theorem \ref{lbt:any}. Then $W(T_n) = C(T)$. 
\end{Lemma}
\begin{proof} We consider the following two cases.

\textsf{Case-1:} $|C(T)| = 1$.

Let $C(T) = \{w\}$. We first show that $w \in W(T_n)$. Assume that $w \not\in W(T_n)$. Note that there are two possibilities for $W(T_n)$: (1) $|W(T_n)|=1$, (2) $|W(T_n)|=2$. We consider both cases separately, as follows.

\textsf{Subcase-1:} $|W(T_n)|=1$.

In this case, let $W(T_n) = \{w_1\}$. Since $w \not\in W(T_n)$, it follows that $w \neq w_1$. Let $T_1,T_2,\ldots,T_k$ be the components of $T_n-w_1$. Without loss of generality, we may assume that $w \in T_1$. Then, note that $|T_1| \geq n+1$, which is a contradiction with Lemma \ref{lem:wt1}.

\textsf{Subcase-2:} $|W(T_n)|=2$.

In this case, let $W(T_n) = \{w_1,w_2\}$. Since $w \not\in W(T_n)$, it follows that $w \neq w_1$ and $w \neq w_2$. Let $T_1$ and $T_2$ be the two components of $T_n-w_1w_2$. Without loss of generality, assume that $w \in T_1$. Then, note that $|T_1| \geq n+1$, which is a contradiction with Lemma \ref{lem:wt2}.

Thus, in both the subcases above, our assumption that $w \not\in W(T_n)$ is not true and hence $w \in W(T_n)$. We now show that $W(T_n) = \{w\}$. Assume that $W(T_n) = \{w,w'\}$. By Lemma \ref{lem:wt2}, $w'$ is adjacent to $w$. Let $T_n - w' = \{T_1,T_2,\ldots,T_k\}$ such that $w \in T_1$. Then, the branch $T_1$ has more than $|V(T_n)|/2$ vertices, which is a contradiction with Lemma \ref{lem:wt1}. Hence, $W(T_n) = \{w\}$. Therefore, we conclude that $W(T_n) = C(T)$.

\textsf{Case-2:} $|C(T)| = 2$.

Let $C(T) = \{w,w'\}$. We first show that $w,w' \in W(T_n)$. Assume that $w, w' \not\in W(T_n)$. Again, note that there are two possibilities for $W(T_n)$: (1) $|W(T_n)|=1$, (2) $|W(T_n)|=2$. We consider both cases separately as follows.

\textsf{Subcase-1:} $|W(T_n)|=1$.

In this case, let $W(T_n)=\{w_1\}$. Since $w,w' \not\in W(T_n)$, it is clear that $w \neq w_1$ and $w' \neq w_1$. Let $T_1,T_2,\ldots,T_k$ be the component of $T_n-w_1$. Without loss of generality, assume that $w \in T_1$. Then, note that $|T_1| \geq n+1$, which is a contradiction with Lemma \ref{lem:wt1}.

\textsf{Subcase-2:} $|W(T_n)| = 2$.

In this case, let $W(T_n)=\{w_1,w_2\}$. Since $w,w' \not\in W(T_n)$, it is clear that $\{w,w'\} \cap \{w_1,w_2\} = \emptyset$. Then $T_n-w_1w_2$ has two equal-size component, say $T_1$ and $T_2$. Since $ww' \neq w_1w_2$, $w$ and $w'$ belongs to the same component of $T_n-w_1w_2$. Without loss of generality, assume that $w,w' \in T_1$. Then, note that $|T_1| \geq n+2$ which is a contradiction with Lemma \ref{lem:wt2}.

Thus, in both the subcases above, our assumption that $w, w' \not\in W(T_n)$ is not true. Additionally, note that $w$ and $w'$ both must be in $W(T_n)$; otherwise, we would encounter a contradiction similar to Case-1. Therefore, we conclude that $W(T_n) = C(T)$, which completes the proof. \qed \bigskip
\end{proof}

\begin{PROOf} We consider the following two cases.

\textsf{Case-1:} $|W(T_n)|=1$.

In this case, let $C(T) = \{w^*\}$, and let $v_1,v_2,\ldots,v_{n}$ be the vertices of $T$, where $v_1 = w^*$. Let $v'_1,v'_2,\ldots,v'_{n}$ be the newly added vertices, each adjacent to $v_1$. Since every vertex $v_i$ of $T$ is at distance at most $d/2$ from the central vertex when $|C(T)|=1$, and each $v'_i$ is adjacent to the central vertex in $T_n$, it follows that $L_{w^*}(v_i) \leq d/2$ and $L_{w^*}(v'_i) = 1$ in $T_n$, for all $1 \leq i \leq n$. Define a linear order $u_0,u_1,\ldots,u_{2n-1}$ as follows. Set $u_0=v_1, u_{2n-1}=v'_n$, and for $1 \leq t \leq 2n-2$, set
\begin{eqnarray*}
u_t := \left\{
\begin{array}{l}
\begin{tabular}{lll}
$v_{(t+3)/2}$, & \mbox{ if $t$ is odd}, \\
$v'_{t/2}$, & \mbox{ if $t$ is even}.
\end{tabular}
\end{array}
\right.
\end{eqnarray*}
Then, note that $u_0 = w^*$, $L(u_{2n-1}) = 1$, and $u_t$ and $u_{t+1}$ are in different branches of $T_n$. Define $f$ by $f(u_0)=0$ and $f(u_{i+1}) = f(u_i)+d+1-L_{w^*}(u_i)-L_{w^*}(u_{i+1})$ for $0 \leq i \leq 2n-2$.

\textsf{Claim-1:} $f$ is a radio labeling of $T_n$ and $\span(f) = (2n-1)(d+1)-2w(T_n)+1$.

Let $u_i$ and $u_j$ be two arbitrary vertices with $0 \leq i < j \leq 2n-1$. By the definition of the linear order $u_0,u_1,\ldots,u_{2n-1}$, observe that $L_{w^*}(u_t)+L_{w^*}(u_{t+1}) = d(u_t,u_{t+1}) \leq \frac{d}{2}+1$ for all $0 \leq t \leq 2n-2$. If $j-i=1$, then \eqref{def:rn} is clearly satisfied. If $j-i \geq 2$, then by ($\star$) we have 
\begin{equation*}
  \begin{array}{ccl}
  f(u_j)-f(u_i) & = & (j-i)(d+1)-\displaystyle\sum_{t=i}^{j-1}(L_{w^*}(u_t)+L_{w^*}(u_{t+1})) \\
  & \geq & (j-i)(d+1)-\displaystyle\sum_{t=i}^{j-1}\left(\frac{d}{2}+1\right) \\
  & = & (j-i)(d+1)-(j-i)\left(\frac{d}{2}+1\right) \\
  & = & (j-i)\left(\frac{d}{2}\right) \\
  & \geq & d \\
  & \geq & d+1-d(u_i,u_j).
  \end{array}
\end{equation*}
Hence $f$ is a radio labeling of $T_n$, and the span of $f$ is
\begin{eqnarray*}
  \span(f) &=& f(u_{2n-1})-f(u_0) \\
   &=& \sum_{t=0}^{2n-2} (d+1-L_{w^*}(u_t)-L_{w^*}(u_{t+1})) \\ 
   &=& (2n-1)(d+1)-2\sum_{t=0}^{2n-1}L_{w^*}(u_t)+L_{w^*}(u_0)+L_{w^*}(u_{2n-1}) \\
   &=& (2n-1)(d+1)-2w(T_n)+1.
\end{eqnarray*}

\textsf{Case-2:} $|W(T_n)|=2$.

In this case, let $C(T) = \{w,w'\}$, and $T_1$ and $T_2$ be the two components of $T-ww'$. Without loss of generality, assume that $w^* = w$ is the root. Let $v_1,v_2,\ldots,v_{|T_1|}$ be the vertices of $T_1$, and $v_{|T_1|+1},\ldots,v_{n}$ be the vertices of $|T_2|$, such that $v_1=w$ and $v_{n}=w'$. Let $v'_1,\ldots,v'_{|T_1|}$ be the newly added vertices, each adjacent to $w'$, and $v'_{|T_1|+1},\ldots,v'_{n}$ be the newly added vertices, each adjacent to $w$. Since every vertex $v_i$ of $T$ is at distance at most $(d+1)/2$ from the central vertex $w^*=w$ when $|C(T)|=2$, it follows that, in $T_n$, $L_{w^*}(v_i) \leq (d-1)/2$ and $L_{w^*}(v'_i) = 2$ for all $1 \leq i \leq |T_1|$, and $L_{w^*}(v_i) \leq (d+1)/2$ and $L_{w^*}(v'_i) = 1$ for all $|T_1|+1 \leq i \leq n$. Define a linear order $u_0,u_1,\ldots,u_{2n-1}$ of $V(T_n)$ as follows. Set $u_0 = v_1, u_{2n-1}=v_n$, and for $1 \leq t \leq 2n-2$ as follows. 
For $1 \leq t \leq 2|T_1|-1$, set
\begin{eqnarray*}
u_t := \left\{
\begin{array}{ll}
v'_{(t+1)/2}, & \mbox{ if $t$ is odd}, \\
v_{t/2+1}, & \mbox{ if $t$ is even},
\end{array}
\right.
\end{eqnarray*}
and for $2|T_1| \leq t \leq 2n-2$, set
\begin{eqnarray*}
u_t := \left\{
\begin{array}{ll}
v_{(t+1)/2}, & \mbox{ if $t$ is odd}, \\
v'_{t/2+1}, & \mbox{ if $t$ is even}.
\end{array}
\right.
\end{eqnarray*}
Then, note that $u_0 = w^*, L(u_{2n-1})=1$, and $u_t$ and $u_{t+1}$ are in different branches of $T_n$. Define $f$ by $f(u_0)=0$ and $f(u_{i+1}) = f(u_i)+d+1-L_{w^*}(u_i)-L_{w^*}(u_{i+1})$ for $1 \leq i \leq 2n-2$.

\textsf{Claim-2:} $f$ is a radio labeling of $T_n$ and $\span(f) = (2n-1)(d+1)-2w(T_n)+1$.

Let $u_i$ and $u_j$ be two arbitrary vertices with $0 \leq i < j \leq 2n-1$. By the definition of the linear order $u_0,u_1,\ldots,u_{2n-1}$, observe that $L_{w^*}(u_t)+L_{w^*}(u_{t+1}) = d(u_t,u_{t+1}) \leq (d+3)/2$ for all $0 \leq t \leq 2n-2$. If $j-i=1$, then \eqref{def:rn} is clearly satisfied. If $j-i = 2$, then by ($\star$) we have $$f(u_j)-f(u_i) = 2(d+1)-(L_{w^*}(u_i)+L_{w^*}(u_{i+1}))-(L_{w^*}(u_{i+1})+L_{w^*}(u_j)).$$ 
If $L_{w^*}(u_i)+L_{w^*}(u_{i+1}) = L_{w^*}(u_{i+1})+L_{w^*}(u_j) = (d+3)/2$, then observe that $d(u_i,u_j) = 2$, and hence 
$$f(u_j)-f(u_i) = 2(d+1)-2\left(\frac{d+3}{2}\right) = d-1 = d+1-d(u_i,u_j).$$ 
Otherwise, 
$$f(u_j)-f(u_i) \geq 2(d+1)-\left(\frac{d+3}{2}\right)-\left(\frac{d+1}{2}\right) = d \geq d+1-d(u_i,u_j).$$ 
If $j-i \geq 3$, then again by ($\star$) and observing that $d \geq 3$ since $|C(T)|=2$, we have
\begin{equation*}
  \begin{array}{ccl}
    f(u_j)-f(u_i) & = & (j-i)(d+1)-\displaystyle\sum_{t=i}^{j-1}(L_{w^*}(u_t)+L_{w^*}(u_{t+1})) \\
     & \geq & (j-i)(d+1)-(j-i)\left(\frac{d+3}{2}\right) \\
     & = & (j-i)\left(\frac{d-1}{2}\right) \\
     & \geq & d \\
     & \geq & d+1-d(u_i,u_j). 
  \end{array}
\end{equation*} 
Hence, $f$ is a radio labeling of $T_n$, and the span of $f$ is
\begin{eqnarray*}
  \span(f) &=& f(u_{2n-1})-f(u_0) \\
   &=& \sum_{t=0}^{2n-2} (d+1-L_{w^*}(u_t)-L_{w^*}(u_{t+1})) \\
   &=& (2n-1)(d+1)-2\sum_{t=0}^{2n-1}L_{w^*}(u_t)+L_{w^*}(u_0)+L_{w^*}(u_{2n-1}) \\
   &=& (2n-1)(d+1)-2w(T_n)+1,
\end{eqnarray*}
which completes the proof. \qed \bigskip
\end{PROOf}

\begin{PROOF} We give separate proofs for each of the trees $P_{2k+1}$ and $C(2k+1,m)$. Note that it is enough to show that a new tree obtained by adding a vertex to each of the trees $P_{2k+1}$ and $C(2k+1,m)$ is a lower bound tree.

\textsf{Claim-1:} $i_{\rn}(P_{2k+1}) = 1$.

Let $V(P_{2k+1}) = \{v_1,v_2,\ldots,v_{2k+1}\}$ and $E(P_{2k+1}) = \{v_iv_{i+1} : 1 \leq i \leq 2k\}$. Let $P'_{2k+1}$ be the tree obtained by adding a new vertex $v_{2k+2}$ adjacent to $v_{k+1}$. We prove that $P'_{2k+1}$ is a lower bound tree, and then the result follows. It is clear that $W(P'_{2k+1}) = W(P_{2k+1}) = \{v_{k+1}\}$. We fix $w^* = v_{k+1}$ as the root. Define a linear order $u_0,u_1,\ldots,u_{2k+1}$ of $V(P'_{2k+1})$ as follows. Set $u_0 = v_{2k+2}$, and for $1 \leq t \leq 2k+1$, set
\begin{eqnarray*}
u_t := \left\{
\begin{array}{ll}
v_{2k+1-((t-1)/2)}, & \mbox{ if $t$ is odd}, \\
v_{k+1-t/2}, & \mbox{ if $t$ is even}.
\end{array}
\right.
\end{eqnarray*}
Then, note that $u_i$ and $u_{i+1}$ are in different branches of $P'_{2k+1}$ for $0 \leq i \leq 2k$. Moreover, $u_{2k+1} = v_{k+1} = w^*$ and $L(u_0) = 1$. Hence, the conditions (a) and (b) in Theorem \ref{thm:liu} are satisfied.  Define $f$ by $f(u_0) = 0$ and $f(u_{i+1}) = f(u_i)+d+1-L_{w^*}(u_i)-L_{w^*}(u_{i+1})$ for $0 \leq i \leq 2k$. We now prove that $f$ is a radio labeling of $P'_{2k+1}$. Let $u_i$ and $u_j$ be two arbitrary vertices with $0 \leq i < j \leq 2k+1$. Observe that $d(u_t,u_{t+1}) \leq (d+2)/2$, and $u_t$ and $u_{t+1}$ are in different branches of $P'_{2k+1}$ for all $0 \leq t \leq 2k$. Hence, $L_{w^*}(u_t)+L_{w^*}(u_{t+1}) = d(u_t,u_{t+1}) \leq (d+2)/2$ for all $0 \leq t \leq 2k$. If $j-i \geq 2$, then using ($\star$) we have 
\begin{equation*}
  \begin{array}{ccl}
  f(u_j)-f(u_i) & = & (j-i)(d+1)-\displaystyle\sum_{t=i}^{j-1}(L_{w^*}(u_t)+L_{w^*}(u_{t+1})) \\
   & \geq & (j-i)(d+1)-(j-i)\left(\frac{d+2}{2}\right) \\
   & = & (j-i)\left(\frac{d}{2}\right) \\
   & \geq & d \\
   & \geq & d+1-d(u_i,u_j).
  \end{array}
\end{equation*} 
If $j=i+1$, then note that $u_i$ and $u_j$ are in different branches, and hence $d(u_i,u_j) = L_{w^*}(u_i)+L_{w^*}(u_j)$. Therefore, $f(u_j)-f(u_i) = d+1-L_{w^*}(u_i)-L_{w^*}(u_j) = d+1-d(u_i,u_j)$. Hence, $f$ is a radio labeling of $P'_{2k+1}$, and the condition (c) in Theorem \ref{thm:liu} is satisfied. By Theorem \ref{thm:liu}, $P'_{2k+1}$ is a lower bound tree. Therefore, $i_{\rn}(P_{2k+1}) = 1$. The proof of Claim-1 is complete.

\textsf{Claim-2:} $i_{\rn}(C(2k+1,m)) = 1$.

Let $V(C(2k+1,m)) = \{v_1,v_{2k+1},v_i,v_{i,j} : 2 \leq i \leq 2k, 1 \leq j \leq m-2\}$ with $E(C(2k+1,m)) = \{v_1v_2, v_iv_{i+1}, v_iv_{i,j} : 2 \leq i \leq 2k, 1 \leq j \leq m-2\}$. Let $C'(2k+1,m)$ be the tree obtained by adding a new vertex $v_{k+1,m-1}$ adjacent to $v_{k+1}$. We prove that $C'(2k+1,m)$ is a lower bound tree, and then the results follows. It is clear that $W(C'(2k+1,m)) = W(C(2k+1,m)) = \{v_{k+1}\}$. We fix $w^* = v_{k+1}$ as the root. Define a linear order $u_0,u_1,\ldots,u_{n-1}$ of $V(C'(2k+1,m))$, where $n = (2k-1)(m-1)+3$, as follows. Set $u_0 = v_{k+1,m-1}, u_1=v_{2k+1}, u_2 = v_1, u_{n-2} = v_{2,m-2}, u_{n-1} = v_{k+1}$,  and set 
\begin{eqnarray*}
u_t := v_{i,j}, \mbox{  where } t := \left\{
\begin{array}{lll}
3j+2, & \mbox{ if $i=2, 1 \leq j \leq m-3$}, \\
3j, & \mbox{ if $i = k+1, 1 \leq j \leq m-2$}, \\
3j+1, & \mbox{ if $i = 2k, 1 \leq j \leq m-2$},
\end{array}
\right.
\end{eqnarray*}
to obtain $u_3,\ldots,u_{3m-5}$. Set 
\begin{eqnarray*}
u_t := v_{i,j}, \mbox{  where } t := \left\{
\begin{array}{lll}
(2(k-i)+3)(m-2)+2j, & \mbox{ if $3 \leq i \leq k, 1 \leq j \leq m-2$}, \\
(2(2k-i)+1)(m-2)+2j+1, & \mbox{ if $k+2 \leq i \leq 2k-1, 1 \leq j \leq m-2$},
\end{array}
\right.
\end{eqnarray*}
to obtain $u_{3m-4},\ldots,u_{n-2k-1}$. Finally, set
\begin{eqnarray*}
u_t := v_{i}, \mbox{  where } t := \left\{
\begin{array}{lll}
(2k-1)(m-2)+2(i-1), & \mbox{ if $2 \leq i \leq k$}, \\
(2k-1)(m-2)+2(i-k)-1, & \mbox{ if $k+2 \leq i \leq 2k$},
\end{array}
\right.
\end{eqnarray*}
to obtain $u_{n-2k},\ldots,u_{n-3}$. 

Then, note that $u_i$ and $u_{i+1}$ are in different branches for all $0 \leq i \leq n-2$. Moreover, $u_{n-1} = v_{k+1} = w^*$ and $L(u_0) = 1$. Hence, the conditions (a) and (b) in Theorem \ref{thm:liu} are satisfied. Define $f$ by $f(u_0) = 0$ and $f(u_{i+1}) = f(u_i)+d+1-L_{w^*}(u_i)-L_{w^*}(u_{i+1})$ for $0 \leq i \leq n-2$. We now prove that $f$ is a radio labeling of $C'(2k+1,m)$. Let $u_i$ and $u_j$ be two arbitrary vertices with $0 \leq i < j \leq n-1$. If $j-i \geq 4$, then for any $0 \leq t \leq n-3$, observe that $\min\{d(u_t,u_{t+1}),d(u_{t+1},u_{t+2})\} = \min\{L_{w^*}(u_t)+L_{w^*}(u_{t+1}), L_{w^*}(u_{t+1})+L_{w^*}(u_{t+2})\} = (d+2)/2$ and $\max\{d(u_t,u_{t+1}),d(u_{t+1},u_{t+2})\} = \max\{L_{w^*}(u_t)+L_{w^*}(u_{t+1}), L_{w^*}(u_{t+1})+L_{w^*}(u_{t+2})\} \leq d$. Hence, in this case, by ($\star$) we have
\begin{equation*}
  \begin{array}{ccl}
    f(u_j)-f(u_i) & = & (j-i)(d+1)-\displaystyle\sum_{t=i}^{j-1}(L_{w^*}(u_t)+L_{w^*}(u_{t+1})) \\
     & \geq & (j-i)(d+1)-\left(\frac{j-i}{2}\right)\left(\frac{d+2}{2}\right)-\left(\frac{j-i}{2}\right)(d) \\
     & = & (j-i)\left(\frac{d+2}{4}\right) \\
     & \geq & d+2 \\ 
     & > & d+1-d(u_i,u_j).
  \end{array}
\end{equation*}
If $j-i = 3$, then for any $0 \leq t \leq n-4$, again observe that $d(u_t,u_{t+1})+d(u_{t+1},u_{t+2})+d(u_{t+2},u_{t+3}) = L_{w^*}(u_t)+2L_{w^*}(u_{t+1})+2L_{w^*}(u_{t+2})+L_{w^*}(u_{t+3}) \leq 2d+2$. Hence, in this case, by ($\star$) we have 
\begin{equation*}
  \begin{array}{ccl}
    f(u_j)-f(u_i) & = & 3(d+1)-L_{w^*}(u_i)-2L_{w^*}(u_{i+1})-2L_{w^*}(u_{i+2})-L_{w^*}(u_{i+3}) \\
       & \geq & 3(d+1)-2d-2 \\ 
       & = & d+1 \\
       & > & d+1-d(u_i,u_j). 
  \end{array}
\end{equation*}
Thus, $f$ is a radio labeling. Assume that $j = i+2$. If $0 \leq i < j \leq 3m-4$, then we consider the following three cases.
\begin{enumerate}[\rm (a)]
  \item If $i \equiv 0$ (mod $3$), then note that $L_{w^*}(u_i) = 1$, $L_{w^*}(u_{i+1}) = d/2$, $L_{w^*}(u_{i+2}) = d/2$ and $d(u_i,u_j) = (d+2)/2$. Hence, using ($\star$) we have  
    \begin{equation*}
      \begin{array}{ccl}
        f(u_j)-f(u_i) & = & 2(d+1)-L_{w^*}(u_i)-2L_{w^*}(u_{i+1})-L_{w^*}(u_j) \\
         & = & 2(d+1)-1-2\left(\frac{d}{2}\right)-\left(\frac{d}{2}\right) \\
         & = & \frac{d}{2}+1 \\
         & > & d+1-d(u_i,u_j).
      \end{array}
    \end{equation*}
    \item If $i \equiv 1$ (mod $3$), then note that $L_{w^*}(u_i) = d/2$, $L_{w^*}(u_{i+1}) = d/2$, $L_{w^*}(u_{i+2}) = 1$ and $d(u_i,u_j) = (d+2)/2$. Hence, using ($\star$) we have  
    \begin{equation*}
      \begin{array}{ccl}
        f(u_j)-f(u_i) & = & 2(d+1)-L_{w^*}(u_i)-2L_{w^*}(u_{i+1})-L_{w^*}(u_j) \\
         & = & 2(d+1)-\left(\frac{d}{2}\right)-2\left(\frac{d}{2}\right)-1 \\
         & = & \frac{d}{2}+1 \\
         & > & d+1-d(u_i,u_j).
      \end{array}
    \end{equation*}
  \item If $i \equiv 2$ (mod $3$), then note that $L_{w^*}(u_i) = d/2$, $L_{w^*}(u_{i+1}) = 1$, $L_{w^*}(u_{i+2}) = d/2$ and $d(u_i,u_j)=d$. Hence, again using ($\star$) we have 
    \begin{equation*}
      \begin{array}{ccl}
        f(u_j)-f(u_i) & = & 2(d+1)-L_{w^*}(u_i)-2L_{w^*}(u_{i+1})-L_{w^*}(u_j) \\
        & = & 2(d+1)-\left(\frac{d}{2}\right)-2(1)-\left(\frac{d}{2}\right) \\
        & = & d \\
        & > & d+1-d(u_i,u_j).
      \end{array}
    \end{equation*}
\end{enumerate}
If $i=3m-5$ or $3m-4$, then it is easy to verify that $f$ is a radio labeling. Next, if $3m-3 \leq i < j \leq n-2k$, then note that $(d+2)/2 \leq L_{w^*}(u_t)+L_{w^*}(u_{t+1}) \leq (d+4)/2$ for all $i \leq t \leq j-1$. Moreover, the following two possibilities arise. 
\begin{enumerate}[\rm (a)]
  \item If $L_{w*}(u_i)+L_{w^*}(u_{i+1}) = L_{w*}(u_{i+1})+L_{w^*}(u_{j}) = (d+2)/2$, then $d(u_i,u_j) = 2$. Hence by ($\star$) we get 
\begin{equation*}
  \begin{array}{ccl}
    f(u_j)-f(u_i) & = & 2(d+1)-(L_{w^*}(u_i)+L_{w^*}(u_{i+1}))-(L_{w^*}(u_{i+1})+L_{w^*}(u_{j})) \\
    & = & 2(d+1)-\left(\frac{d+2}{2}+\frac{d+2}{2}\right) \\
    & = & d \\ 
    & > & d+1-d(u_i,u_j).
  \end{array}
\end{equation*}
  \item If $L_{w*}(u_i)+L_{w^*}(u_{i+1}) \neq L_{w*}(u_{i+1})+L_{w^*}(u_j)$, then $d(u_i,u_j) = 3$. Hence by ($\star$) we get 
\begin{equation*}
  \begin{array}{ccl}
    f(u_j)-f(u_i) & = & 2(d+1)-(L_{w^*}(u_i)+L_{w^*}(u_{i+1}))-(L_{w^*}(u_{i+1})+L_{w^*}(u_j)) \\
    & = & 2(d+1)-\left(\frac{d+2}{2}+\frac{d+4}{2}\right) \\
    & = & d-1 \\ 
    & > & d+1-d(u_i,u_j).
  \end{array}
\end{equation*}
\end{enumerate}
Hence, $f$ is a radio labeling. Similarly, if $n-2k-1 \leq i < j \leq n-1$, then using the above approach, it is easy to verify that $f$ is a radio labeling. Finally, if $j = i+1$, then clearly $f$ is a radio labeling. Thus, the condition (c) in Theorem \ref{thm:liu} is satisfied. By Theorem \ref{thm:liu}, $C'(2k+1,m)$ is a lower bound tree. Therefore, $i_{\rn}(C(2k+1,m))=1$, which completes the proof of Claim-2. \qed \smallskip
\end{PROOF}

\subsection{Illustrations}
In this section, we present some examples that help in understanding the results. In the following two examples, we illustrate the procedure for converting any tree $T$ into a lower bound tree and provide optimal radio labeling of the newly obtained tree using Theorem \ref{lbt:any}. 

\begin{Example} In Figure \ref{Fig1W1}, a tree $T$ (which is not a lower bound tree) with $|C(T)|=1$, and a tree $T_n$ obtained by the procedure described earlier, along with its optimal radio labeling, are shown.
\begin{figure}[H]
\centering
\includegraphics[width=5.8in]{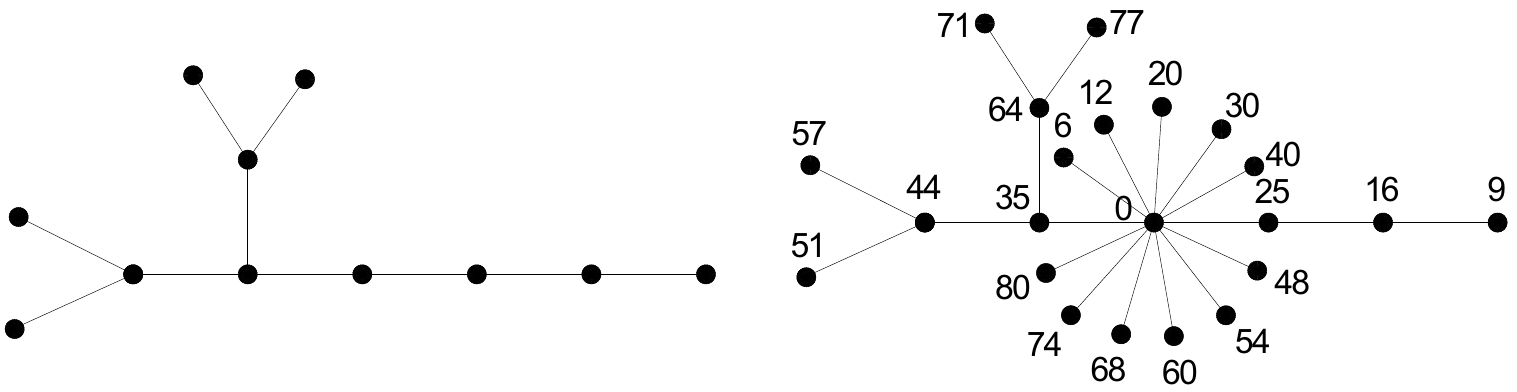}
\caption{A tree $T$ with $|C(T)|=1$ and $\rn(T) \neq lb(T)$ on the left, and a tree $T_n$ obtained from $T$ along with its optimal radio labeling, where $\rn(T) = lb(T)$, on the right.}\label{Fig1W1}
\end{figure}
\end{Example}

\begin{Example} In Figure \ref{Fig1W2}, a tree $T$ (which is not a lower bound tree) with $|C(T)|=2$, and a tree $T_n$ obtained by the procedure described earlier, along with its optimal radio labeling, are shown.
\begin{figure}[H]
\centering
\includegraphics[width=6in]{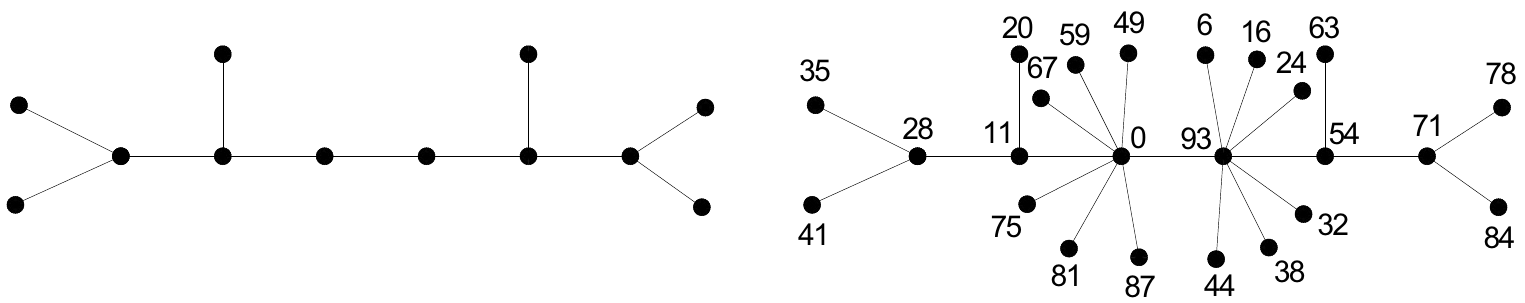}
\caption{A tree $T$ with $|C(T)|=2$ and $\rn(T) \neq lb(T)$ on the left, and a tree $T_n$ obtained from $T$ along with its optimal radio labeling, where $\rn(T) = lb(T)$, on the right.}\label{Fig1W2}
\end{figure}
\end{Example}

In the next two examples, we illustrate the procedure of Theorem \ref{rn:index2} for the trees $P_7$ and $C(7,4)$. 

\begin{Example} In Figure \ref{Fig2}, an ordering of vertices and an optimal radio labeling of $P_7$ and $P'_7$ are shown. Observe that $\rn(P_7) = 20 = lb(P_7)+1$ and $\rn(P'_7) = 24 = lb(P'_7)$. Hence, $i_{\rn}(P_7) = 1$.
\begin{figure}[H]
\centering
\includegraphics[width=6in]{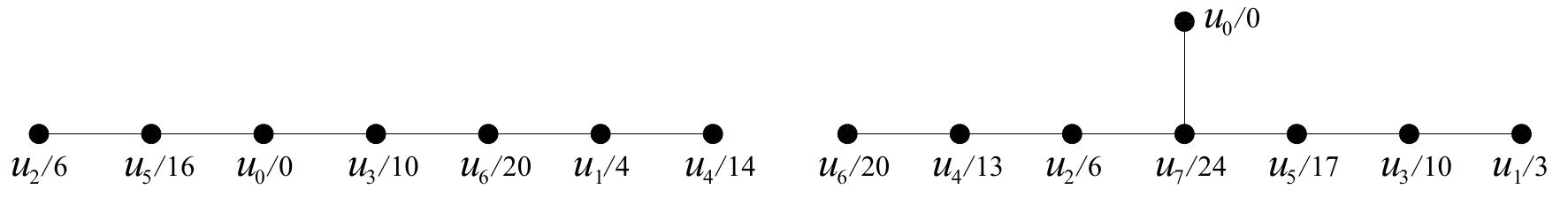}
\caption{Two trees $P_7$ and $P'_7$ along with their optimal radio labelings on the left and right, respectively.}\label{Fig2}
\end{figure}
\end{Example} 

\begin{Example} In Figure \ref{Cater}, an ordering of vertices and an optimal radio labeling of $C(7,4)$ and $C'(7,4)$ are shown. Observe that $\rn(C(7,4)) = 46 = lb(C(7,4))+1$ and $\rn(C'(7,4)) = 50 = lb(C'(7,4))$. Hence, $i_{\rn}(C'(7,4)) = 1$.
\begin{figure}[H]
\centering
\includegraphics[width=6in]{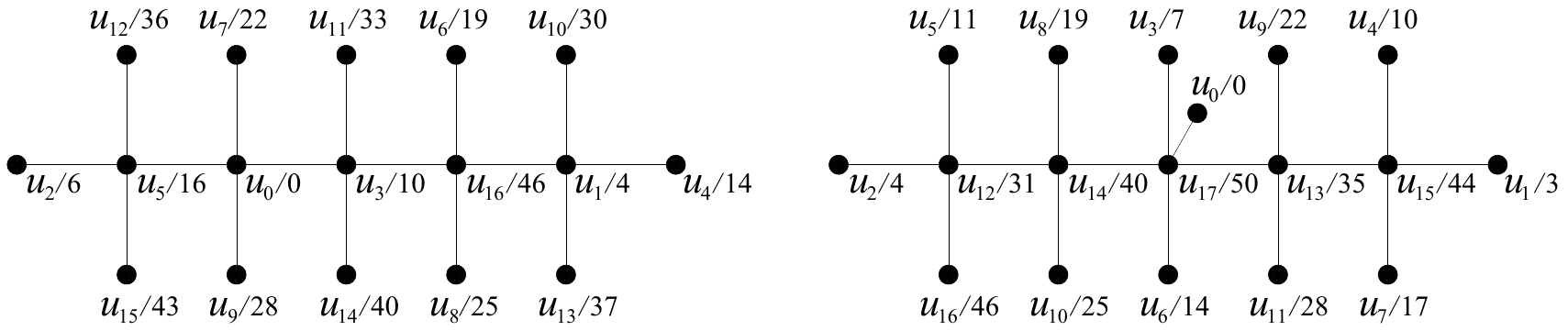}
\caption{Two trees $C(7,4)$ and $C'(7,4)$ along with their optimal radio labelings on the left and right, respectively.}\label{Cater}
\end{figure}
\end{Example}

\section{Further scope of research}

As stated in Theorem \ref{thm:BnmLevel}, $T^1_{2,m_1,\ldots,m_{h-1}}$, $T^2_{2,m_1,\ldots,m_{h-1}}$, where $T^2_{2,m_1,\ldots,m_{h-1}} \neq P_{2h}$, and $T_{h}$ are non-lower bound trees. It seems that $i_{\rn}(T) >1$ for $T \in \{T^1_{2,m_1,\ldots,m_{h-1}}, T^2_{2,m_1,\ldots,m_{h-1}},T_{h}\} \setminus \{P_{2h}\}$. Furthermore, it is both interesting and challenging to determine the lower bound index for the radio number of these trees. Therefore, we pose the following question.

\begin{Question} Determine $i_{\rn}(T)$ for $T \in \{T^1_{2,m_1,\ldots,m_{h-1}}, T^2_{2,m_1,\ldots,m_{h-1}},T_{h}\} \setminus \{P_{2h}\}$.
\end{Question} 


\end{document}